\documentclass[11pt,a4paper,reqno]{amsart}
\usepackage[utf8]{inputenc}
\usepackage[T1]{fontenc}
\usepackage{lmodern}
\usepackage{faktor}
\usepackage{microtype}

\usepackage[inline]{enumitem} 
\setlist[enumerate,1]{leftmargin=*} 

\usepackage{tikz-cd}   

\usepackage{amssymb}   
\usepackage{stmaryrd}
\newcommand\fslash{\!\!\!\fatslash}
\usepackage{mathtools}

\usepackage[svgnames,x11names,dvipsnames]{xcolor} 

\usepackage[colorlinks,linkcolor=Red3,citecolor=Red3,urlcolor=Cyan3]{hyperref}
\usepackage{orcidlink}
\usepackage[capitalise,noabbrev]{cleveref}  

\AddToHook{env/theorem/begin}
  {\crefalias{equation}{theorem}}

\AddToHook{env/proposition/begin}
  {\crefalias{equation}{proposition}}

\AddToHook{env/lemma/begin}
  {\crefalias{equation}{lemma}}

\AddToHook{env/corollary/begin}
  {\crefalias{equation}{corollary}}

\AddToHook{env/definition/begin}
  {\crefalias{equation}{definition}}

\AddToHook{env/remark/begin}
  {\crefalias{equation}{remark}}

\AddToHook{env/example/begin}
  {\crefalias{equation}{example}}

\makeatletter
\providecommand\@dotsep{5}
\makeatother

\newtheorem{theorem}[equation]{Theorem}
\newtheorem{corollary}[equation]{Corollary}
\newtheorem{lemma}[equation]{Lemma}
\newtheorem{proposition}[equation]{Proposition}

\theoremstyle{definition}
\newtheorem{definition}[equation]{Definition}
\newtheorem{example}[equation]{Example}

\theoremstyle{remark}
\newtheorem{remark}[equation]{Remark}

\numberwithin{equation}{section}

\newtheorem{maintheorem}{Theorem}

\crefname{maintheorem}{Theorem}{Theorems}

\DeclareMathOperator{\Sch}{{\mathbf{Sch}}}

\NewDocumentCommand{\Schfpqc}{ o }{%
	\IfNoValueTF{#1}
	{{\mathbf{Sch}}_{\mathrm{fpqc}}}
	{({\mathbf{Sch}/#1)}_{\mathrm{fpqc}}}%
}

\NewDocumentCommand{\Schfppf}{ o }{%
	\IfNoValueTF{#1}
	{{\mathbf{Sch}}_{\mathrm{fppf}}}
	{({\mathbf{Sch}/#1)}_{\mathrm{fppf}}}%
}

\newcommand{\Z}{{\mathbb{Z}}}
\newcommand{\bbC}{{\mathbb{C}}}
\DeclareMathOperator{\D}{{\mathbb{D}}}

\DeclareMathOperator{\PS}{{\mathbf{PS}}}
\DeclareMathOperator{\Sh}{{\mathbf{Sh}}}
\DeclareMathOperator{\QCoh}{{\mathbf{QCoh}}}

\newcommand{\dd}{\mathrm{d}}

\newcommand{\hHom}{{\mathcal{H}\kern-0.12em\mathit{om}}}
\DeclareMathOperator{\Tors}{Tors}
\DeclareMathOperator{\Hom}{Hom}

\DeclareMathOperator{\Isom}{Isom}
\newcommand{\hIsom}{{\mathcal{I}\kern-0.12em\mathit{som}}}

\DeclareMathOperator{\Tr}{Tr}

\DeclareMathOperator{\Proj}{Proj}
\DeclareMathOperator{\Spec}{Spec}
\DeclareMathOperator{\Spf}{Spf}

\DeclareMathOperator{\Pic}{Pic}

\renewcommand{\k}{\Bbbk}

\DeclareMathOperator{\res}{res}

\DeclareMathOperator{\Id}{Id}
\DeclareMathOperator{\Aut}{Aut}
\DeclareMathOperator{\AutpD}{\Aut^{+}\D}

\newcommand{\GG}{\mathbb{G}}
\newcommand{\cG}{\mathcal{G}}
\newcommand{\cA}{\mathcal{A}}

\newcommand{\cH}{\mathcal{H}}

\renewcommand\O{\mathcal{O}}

\newcommand{\C}{\mathcal{C}}
\newcommand{\X}{\mathcal{X}}
\newcommand{\Xsm}{X^{\mathrm{sm}}}

\newcommand{\wpi}{\widehat{\pi}_{*}}
\newcommand{\PC}{\mathbf{PC}}

\newcommand{\RC}{\mathbf{RC}_r}

\newcommand{\V}{\mathcal{V}}

\newcommand{\wV}{\widehat{\mathcal{V}}}
\newcommand{\W}{\mathcal{W}}
\newcommand{\B}{\mathcal{B}}

\newcommand{\I}{\mathcal{I}}

\newcommand{\F}{\mathcal{F}}
\newcommand{\Sym}[1][\bullet]{\operatorname{Sym}^{#1}}
\newcommand{\pb}[1]{\widehat{#1}^{*}}
\newcommand{\Lau}[1][z]{(\!(#1)\!)}
\newcommand{\pow}[1][z]{[\![#1]\!]}

\newcommand{\N}{\mathcal{N}}
\renewcommand{\P}{\mathbb{P}}

\renewcommand{\L}{\mathcal{L}}
\newcommand{\pr}{\operatorname{pr}}

\newcommand{\ctensor}{\widehat{\otimes}}

\newcommand\fg{\mathfrak{g}}
\DeclareMathOperator\Res{Res}

\makeatletter
\newcommand*{\doublerightarrow}[2]{\mathrel{
		\settowidth{\@tempdima}{$\scriptstyle#1$}
		\settowidth{\@tempdimb}{$\scriptstyle#2$}
		\ifdim\@tempdimb>\@tempdima \@tempdima=\@tempdimb\fi
		\mathop{\vcenter{
				\offinterlineskip\ialign{\hbox to\dimexpr\@tempdima+1em{}\cr
					\rightarrowfill\cr\noalign{\kern.5ex}
					\rightarrowfill\cr}}}\limits^{\!#1}_{\!#2}}}
\makeatother

\begin{document}
\title{The stack of rigidified curves}
\author[A. L. Mu{\~n}oz Casta\~neda]{A. L. Mu{\~n}oz Casta\~neda\orcidlink{0000-0001-6993-9110}}
\address{Departamento de Matem{\'a}ticas, Universidad de Le{\'o}n}
\email{amunc@unileon.es}
\author[F. J. Plaza Mart{\'i}n]{F. J. Plaza Mart{\'i}n\orcidlink{0000-0002-5532-7567}}
\address{Departamento de Matem{\'a}ticas, Universidad de Salamanca}
\email{fplaza@usal.es}
\thanks{Author 1 ORCID: 0000-0001-6993-9110 Author 2 ORCID: 0000-0002-5532-7567.}
\thanks{Research of both authors supported by grant PID2023-150787NB-I00 from the Ministerio de Ciencia e Innovación (Government of Spain).}

\begin{abstract}

A rigidified $r$-pointed curve is a pointed curve equipped with formal
coordinates at its $r$ marked points. Over an arbitrary base, however, completion
along the marked section may be a nontrivial fpqc form of a power-series
algebra, so global coordinates need not exist. We develop the relative theory
on $\Schfpqc$: more concretely, we introduce split sheaves of power series, show that their
stack $\PS^{\times r}$ is a neutral gerbe, and construct the fpqc stack $\RC$
of rigidified $r$-pointed curves. The forgetful morphism $\RC\to\PC_r$ to the
stack of pointed curves is an equivalence, inducing canonical equivalences of
topoi, categories of quasi-coherent modules, and deformation categories for
objects over fields. We also present $\RC\to\PC_r\times_{\Schfpqc}\PS^{\times r}$
as a torsor under the coordinate-automorphism sheaf $\cG$ and recover $\PC_r$
by rigidifying $[\RC/\cG]$ by its relative inertia. Our approach allows to characterize the residue as a morphism of modules over the localized site $\Schfpqc[S]$. The framework recovers the standard
Tsuchiya--Ueno--Yamada-type construction of the  relative affine Kac--Moody algebras and quasi-coherent sheaves
of coinvariants on $\RC$ and $\PC_r$.
\end{abstract}
\maketitle

\tableofcontents{}

\section{Introduction}

Rigidified curves are pointed curves enhanced by formal local data. More precisely, a rigidified $r$-pointed curve over a field $\k$ is (up to isomorphism) a tuple $(X,(x_1,\dots,x_r),\phi)$ consisting of a proper, geometrically reduced, and geometrically connected curve $X$ over $\k$, an ordered $r$-tuple of pairwise distinct smooth $\k$-rational points $x_1,\dots,x_r\in X$ meeting every irreducible component of $X_{\overline{\k}}$, and a continuous isomorphism of augmented topological $\k$-algebras
\[
\phi\colon \prod_{i=1}^r \k\pow \xrightarrow{\ \sim\ } \widehat{\O}_{X,x}, \qquad x=x_1+\dots+x_r.
\]
For $r=1$, this is the classical triple $(X,x,\phi)$ consisting of a curve, a smooth point, and a formal coordinate at that point.

These objects belong to the classical circle of ideas surrounding the Krichever construction and the Sato Grassmannian: Krichever introduced algebro-geometric constructions of solutions to integrable hierarchies~\cite{krichever}, and Mumford, Segal--Wilson, and Mulase developed related Grassmannian formulations~\cite{Mumford-Toda,segal-wilson,mulase}. There is also an arithmetic side to this conceptual framework, connected with residues of differentials on curves~\cite{Tate}, determinant groupoids, and explicit reciprocity laws~\cite{ArbarelloDeConciniKac-Wedge}.

The same formal local data occur in mathematical physics and representation theory. Arbarello--De Concini--Kac--Procesi connect moduli of curves with representation theory and the Grassmannian formalism~\cite{adkp}. In conformal field theory, Tsuchiya--Ueno--Yamada work with local families of pointed stable curves and formal neighborhoods in the construction of sheaves of vacua and conformal blocks~\cite{TUY}. Closely related formal data also enter the algebraic proofs of the Verlinde formula by Faltings and Beauville--Laszlo~\cite{Faltings1994,Beauville-Laszlo-conformal}. In the vertex- and chiral-algebra literature, formal coordinates and their automorphism groups are structural ingredients in the work of Beilinson--Drinfeld~\cite{Beilinson-Drinfeld} and Frenkel--Ben-Zvi~\cite{frenkel_benzvi}.

Nevertheless, the passage to the relative setting is not straightforward. A family of $r$-pointed curves over a scheme $S$ is a tuple $(X,S,\pi,D)$, where $X$ is an algebraic space, $\pi\colon X\to S$ is proper, flat, and of finite presentation with geometrically reduced and geometrically connected fibers of dimension one, and $D=(D_1,\dots,D_r)$ is an ordered $r$-tuple of pairwise disjoint effective Cartier divisors contained in the smooth locus of $\pi$ such that each composite $D_i\hookrightarrow X\xrightarrow{\pi} S$ is an isomorphism and every irreducible component of each geometric fiber meets at least one $D_i$ (\cref{def:fam-pointed-curves}). A naive relative analogue of formal coordinates would require a global isomorphism of augmented topological $\O_S$-algebras
\begin{equation*}
\prod_{i=1}^r \O_S\pow \xrightarrow{\ \sim\ } \wpi\O_X,
\end{equation*}
where $D=D_1+\dots+D_r$ and $\wpi\O_X$ denotes the inverse limit $\varprojlim_{n\geq 1}\pi_*(\O_X/\O_X(-nD))$. This requirement is too restrictive, since it excludes many geometric families. Already over an affine base, the completion along $D$ can be twisted by nontrivial conormal line bundles $\I_{D_i}/\I_{D_i}^2$, and over general bases---such as the elliptic fibration over $\P^1_{\Z}$ constructed in \cref{ex:curve-Tate}---no section need induce a globally trivial formal completion.

In many classical applications, one first works locally in a chosen formal coordinate and then proves that the resulting construction is independent of that choice and descends to the original base. One purpose of the relative formalism developed here is to make this second step intrinsic and systematic, rather than repeat ad hoc descent arguments for each construction.

It is important to locate the descent difficulty precisely. The groupoid of globally coordinated families inherits fpqc descent from the families themselves, their completed structure sheaves, and isomorphisms of sheaves. The problems are the possible absence of a global trivialization and the loss of descent information when one passes naively to a set of isomorphism classes. Accordingly, global coordinates must be replaced by a stack-theoretic formulation over $\Schfpqc$ that allows local forms of power series algebras and their coordinate changes to descend.

In this paper we develop this relative framework. Let $\PC_r$ be the stack over $\Schfpqc$ of families of $r$-pointed curves. Using the theory of Tate modules, we introduce \emph{sheaves of power series} as the natural relative counterpart of $(\O_S\pow,\epsilon_0)$, where $\epsilon_0\colon \O_S\pow\to \O_S$ sends $z$ to $0$. In general, an object of $\PS_n$ is an augmented topological Tate $\cA$-algebra that is fpqc-locally isomorphic to $\cA\pow$, where $\cA$ is finite flat of rank $n$ over $\O_S$. The subcategory $\PS^{\times n}$ consists of the {\emph{split}} objects with $\cA=\prod^n\O_S$; in particular, $\PS^{\times r}$ classifies $r$-tuples of sheaves of power series of rank $1$.

We define $\RC$, the category fibered in groupoids over $\Schfpqc$ whose objects are \emph{rigidified $r$-pointed curves}, namely tuples
\[
(X,S,\pi,D,\V^0,\epsilon,\phi),
\]
where $(X,S,\pi,D)$ is a family of $r$-pointed curves, $(\V^0,\epsilon)$ is an object of $\PS^{\times r}(S)$, and $\phi\colon (\V^0,\epsilon)\xrightarrow{\sim}(\wpi\O_X,\epsilon_D)$ is an isomorphism in $\PS^{\times r}(S)$ (\cref{def:rigidified-curve}). When $S=\Spec\k$ for a field $\k$, every sheaf of power series of rank $1$ is isomorphic to $(\k\pow,\epsilon_0)$, recovering the classical notion up to isomorphism.

Notice that $\RC$ is not the stack of pointed curves equipped with a trivialization from the fixed algebra $\prod_{i=1}^r\O_S\pow$: the algebra $\V^0$ varies with the object and is part of the datum. In particular, this construction does not eliminate automorphisms in the usual sense of rigidification. Its usefulness is that it presents $\PC_r$ through the gerbe $\PS^{\times r}$, thereby encoding formal coordinates and their coordinate changes intrinsically and making local coordinate constructions amenable to descent.

Our first main result characterizes the stack of sheaves of power series and attaches a canonical object of $\PS^{\times r}(S)$ to every family of $r$-pointed curves over $S$.

\begin{maintheorem}[{\cref{thm:TA-torsors,rem:TA-stack,thm:pointed-curve-yields-power-series,cor:PC-to-Schfpqc}}]\label{thm:A}
Let $n,r\geq 1$ be integers, and let $\D:=\Spf\Z\pow$ be the formal disk.
\begin{enumerate}
\item The fibered category $\PS^{\times n}\to\Schfpqc$ is a stack in groupoids and a neutral gerbe, canonically equivalent to the stack $\Tors\bigl(\prod^n \Aut\D\bigr)$ of fpqc torsors under $\prod^n \Aut\D$. In particular, every object of $\PS^{\times n}(S)$ is Zariski-locally isomorphic to $\prod_{i=1}^n(\O_S\pow,\epsilon_0)$.
\item For every family of $r$-pointed curves $(X,S,\pi,D)$, the formal completion $(\wpi\O_X,\epsilon_D)$ along $D$ is an object of $\PS^{\times r}(S)$ whose formation commutes with arbitrary base change on $S$. In particular, $(X,S,\pi,D)\mapsto (S,\wpi\O_X,\epsilon_D)$ defines a morphism of stacks $\wpi\colon \PC_r\to \PS^{\times r}$ over $\Schfpqc$.
\end{enumerate}
\end{maintheorem}

Next, we determine the stack-theoretic structure of $\RC$ and its relation with $\PC_r$, including the induced equivalences on topoi, quasi-coherent modules, and deformation categories.

\begin{maintheorem}[{\cref{thm:wM-is-stack-over-Sch,cor:equivalences-Sh-QCoh,cor:equivalences-RS-deformation}}]\label{thm:B}
Let $r\geq 1$ be an integer.
\begin{enumerate}
\item There is a canonical isomorphism of fibered categories over $\Sch$,
\[
\RC \simeq \PC_r \times_{\wpi,\PS^{\times r},\Id} \PS^{\times r}.
\]
In particular, $\RC\to\Schfpqc$ is a stack in groupoids.
\item The forgetful morphism $\RC\to\PC_r$ is an equivalence of stacks in groupoids over $\Schfpqc$ with trivial relative inertia. Consequently, it induces canonical equivalences of topoi $\Sh(\PC_r)\simeq\Sh(\RC)$ and of categories of quasi-coherent modules $\QCoh(\PC_r)\simeq\QCoh(\RC)$. Moreover, $\RC$ satisfies the Rim--Schlessinger condition \emph{(RS)}, and for every field $k$ and every object $\X_0=(X_0,\Spec k,\pi_0,D_0,\V_0^0,\epsilon_0,\phi_0)\in \RC(\Spec k)$, the deformation categories of $(\RC,\X_0)$ and $(\PC_r,(X_0,\Spec k,\pi_0,D_0))$ are equivalent.
\end{enumerate}
\end{maintheorem}

We further obtain a torsor and rigidified quotient presentation of $\PC_r$ in terms of $\RC$, analogous to the classical double-quotient descriptions of the moduli stack of vector bundles on a curve~\cite{Beauville-Laszlo-conformal,faltings,knr}.

\begin{maintheorem}[{\cref{thm:wM-bitorsor,thm:doublequotient}}]\label{thm:C}
Let $\cG$ denote the relative automorphism group sheaf of the universal sheaf of power series over $\PS^{\times r}$. The natural morphism $\RC\to\PC_r\times_{\Schfpqc}\PS^{\times r}$ is canonically a $\cG$-torsor. Moreover, rigidifying the quotient stack $[\RC/\cG]$ by its relative inertia over $\PC_r$ recovers the pointed-curve stack:
\[
[\RC/\cG]\fslash \I_{[\RC/\cG]/\PC_r} \simeq \PC_r.
\]
\end{maintheorem}

This paper finishes with two applications of this formalism: arithmetic and mathematical physics.
First, let us endow $\PS_S$ with the topology inherited from $\Schfpqc[S]$. Let $\O$ and $\widetilde\Omega^c$ be the sheaves on it defined by $\O(\V^0, \cA,\epsilon) := \Gamma(T, \O_T)$ and $\widetilde\Omega^c (\V^0, \cA,\epsilon) := \Gamma(T, \Omega^{c}_{\V/\cA})$. Thus, $\PS_S$ is a ringed site and $\widetilde\Omega^c$ is a sheaf of $\O$-modules. We then establish a very general characterization of the residue, which indeed, it is deeply related to the residue theorem (\cref{cor:thm-residues}). 
\begin{maintheorem}[{\cref{thm:TrRes}}]%
Consider the substack $\iota: \PS_S^{\text{f.\`et.}}\to \PS_S$ consisting of triples $(\V^0,\cA,\epsilon)$ over $T$ such that $\O_T\to \cA$ is finite \`etale and endow it with the inherited topology. 

The sheaf of $\iota^* \O$-modules consisting of continuous morphisms $\rho: \iota^* \widetilde\Omega^c \to \iota^* \O$ is the invertible sheaf generated by $\Tr\circ\Res$. 
\end{maintheorem}
Second, over $\Schfpqc[\bbC]$, given a finite-dimensional simple Lie algebra $\fg$ and an $r$-tuple $\vec\lambda$ of dominant integral weights at a fixed level, the sheaf of coinvariants $\W_{\vec\lambda}$ belongs to $\QCoh(\RC)$ and, via the equivalence $\RC\simeq\PC_r$ of \cref{thm:B}, defines an object of $\QCoh(\PC_r)$. 

We conclude by outlining the organization of the paper. Throughout, we work over the site $\Schfpqc$. \cref{sec:power-series-sheaves} is devoted to sheaves of power series: we review Sato systems and their associated Tate modules (\cref{sec:Tate-modules}, \cref{prop:Sato-system-properties}), modeled on Drinfeld's elementary Tate modules~\cite[\S3]{Drinfeld-Infinite}, globalize them to sheaves of Tate $\O_S$-modules over an arbitrary scheme $S$ (\cref{sec:Tate-sheaves}), introduce sheaves of power series of rank $n$ (\cref{def:TA}), prove \cref{thm:A}(1), and classify isomorphism classes of rank-$1$ sheaves of power series over affine schemes (\cref{prop:Tate-algebra-splitting-criterion}) and over $\P^1_{\Z}$ (\cref{prop:Tate-algebra-P1Z}). \cref{sec:curves} studies pointed and rigidified curves in the relative setting, establishing base-change and descent properties (\cref{sec:Pointed-Curves}), proving \cref{thm:A}(2), constructing the pullback of rigidified curves (\cref{prop:pullback-rig-curve}), and analyzing the explicit characteristic-free rational elliptic fibration over $\P^1_{\Z}$ in \cref{ex:curve-Tate}. \cref{sec:stacks} forms the core of the paper: after verifying that $\PC_r$ is an fpqc stack (\cref{prop:Curves-to-Schfpqc}), we prove \cref{thm:B} and \cref{thm:C}. Finally, \cref{sec:application-future} characterize the residue map in terms of a morphism of sheaves over a site, relate this with the Theorem of the Residues and  attaches affine Kac--Moody Lie algebras $\widehat{\fg}(\V^0,\cA,\epsilon)$ and sheaves of coinvariants $\W_{\vec{\lambda}}(\X)$ over $\Schfpqc[\bbC]$.

\section{Sheaves of power series}\label{sec:power-series-sheaves}

This section introduces \emph{sheaves of power series} which are  the counterpart of the formal disk algebra \(\Bbbk\pow\) in the relative setting. By this we mean augmented topological Tate \(\O_S\)-algebras \((\V^0,\epsilon)\) which are locally isomorphic to \((\O_S\pow,\epsilon_0)\). Remarkably for these sheaves,  locally trivial for the fpqc topology is equivalent to locally trivial for the Zariski topology.  We prove that sheaves of power series  form an fpqc stack \(\PS\),  identify this stack with the stack of torsors under the automorphism sheaf \(\Aut\D\) of the formal disk and classify the isomorphism classes when the base is an affine scheme.

\subsection{Tate modules}\label{sec:Tate-modules}
We say that a module is \emph{lfft} if it is locally free of finite type. If $R$ is a ring, $M$ is a linearly topologized $R$-module, and $R\to R'$ is a ring homomorphism, we write $M\ctensor_R R'$ for the completed tensor product in the sense of~\cite[\href{https://stacks.math.columbia.edu/tag/0AMU}{Definition 0AMU}]{stacks-project}, where $R'$ is endowed with the discrete topology. Thus
 $M\ctensor_R R' \simeq \varprojlim_{U\subseteq M}(M/U)\otimes_R R'$, 
where $U$ runs through the open submodules of $M$.

\begin{definition}\label{def:sato-system}
Let $R$ be a ring. A \emph{Sato $R$-system} is a family $\{M^n\}_{n\in\Z}$ of $R$-modules such that, for every $n\in\Z$, the following conditions hold:
\begin{enumerate}
  \item $M^n\subseteq M^{n+1}$, and $M^{n+1}/M^n$ is lfft over $R$.
  \item $M^n$ is separated and complete for the linear topology for which
  $\{M^m\}_{m\leq n}$ is a fundamental system of neighborhoods of $0$.
\end{enumerate}
\end{definition}

\begin{proposition}\label{prop:Sato-system-properties}
Let $\{M^n\}_{n\in\Z}$ be a Sato $R$-system, and set
\[
  M:=\varinjlim_n M^n.
\]
Then the following assertions hold.
\begin{enumerate}
  \item For every $m\in\Z$, the canonical map $M^m\to M$ is injective. We
  henceforth identify $M^m$ with its image in $M$.
  \item For every $m\in\Z$, the $R$-module $M/M^m$ is projective.
  \item Endowed with the linear topology for which $\{M^m\}_{m\in\Z}$ is a
  fundamental system of neighborhoods of $0$, the module $M$ is separated and
  complete.
  \item The topological $R$-module $M$ is an elementary Tate $R$-module in the
  sense of Drinfeld (see~\cite[\S3]{Drinfeld-Infinite} for the definition).
\end{enumerate}
The topological $R$-module $M$ will be called the \emph{Tate module associated with} $\{M^n\}_{n\in\Z}$.
\end{proposition}
\begin{proof}\leavevmode
\begin{enumerate}
	\item For $m \leq n$, the sequence $0 \to M^{m} \to M^{n} \to M^{n}/M^{m} \to 0$ is exact. Taking filtered colimits in $n$ proves~(1).

\item By induction on $n-m$, for $n \geq m$ one has $M^{n}/M^{m} \simeq \bigoplus_{m \leq k < n} M^{k+1}/M^{k}$. Passing to $\varinjlim_n$ yields $M/M^{m} \simeq \bigoplus_{k \geq m} M^{k+1}/M^{k}$. Each successive quotient $M^{k+1}/M^{k}$ is lfft and hence finite projective. Therefore the direct sum above is projective.

\item Separatedness follows from the exact sequence of the proof of~(1) and the completeness of $M^n$.  Set $\widehat{M} := \varprojlim_m M/M^{m}$. By~(2), $M/M^{m}$ is projective for every $m$, and the transition maps are surjective.  One identifies $\widehat{M}$ with the subgroup of $\prod_{k \in \Z} M^{k+1}/M^{k}$ consisting of sequences eventually zero for $k \gg 0$.  On the other hand, completeness of each $M^{n}$
(Definition~\ref{def:sato-system}(2)) means $M^{n} = \varprojlim_{m \leq n} M^{n}/M^{m}$.  Since $M^{n}/M^{m} \simeq \bigoplus_{m \leq k < n} M^{k+1}/M^{k}$ by~(2), the inverse limit identifies $M^{n}$ with $\prod_{k < n} M^{k+1}/M^{k}$.  Passing to $\varinjlim_n$ yields the same description of $M$.  Therefore the canonical map $M \to \widehat{M}$ is an isomorphism, i.e.\ $M$ is complete.

\item This statement is the criterion of~\cite[Theorem~3.2]{Drinfeld-Infinite}
applied to the system $\{M^{n}\}$.\qedhere
\end{enumerate}
\end{proof}
\begin{definition}
Two Sato $R$-systems are \emph{equivalent} if their associated Tate modules are isomorphic as topological $R$-modules.
\end{definition}

\begin{proposition}
The following assertions hold.
\begin{enumerate}
  \item Let $\iota\colon\Z\hookrightarrow\Z$ be an order-preserving injective
  map, and let $\{M^n\}_{n\in\Z}$ be a Sato $R$-system. Then
  $\{M^{\iota(n)}\}_{n\in\Z}$ is a Sato $R$-system equivalent to
  $\{M^n\}_{n\in\Z}$.
  \item Let $\{M_i^n\}_{n\in\Z}$ be Sato $R$-systems, for $i=1,2$, with
  associated Tate modules $M_i$. Let
  $\phi\colon M_1\xrightarrow{\sim}M_2$ be an $R$-linear homeomorphism. Then there exist order-preserving injective maps
  $\iota_1,\iota_2\colon\Z\hookrightarrow\Z$ such that
  \[
 M_1^{\iota_1(n)}\subseteq \phi^{-1}\bigl(M_2^{\iota_2(n)}\bigr)
  \]
  for every $n\in\Z$.
\end{enumerate}
\end{proposition}
\begin{proof}
This follows from the cofinality of order-preserving injective maps
\(\mathbb Z\hookrightarrow\mathbb Z\) and from the definition of the topology
on the associated Tate modules.
\end{proof}

\begin{proposition}\label{prop:base-change-sato}
Let $\{M^{n}\}_{n\in \Z}$ be a Sato $R$-system with Tate module $M$. 
\begin{enumerate}
	\item If  $R \to R'$ is a ring homomorphism, then $\{M^{n}\ctensor_{R} R' \}_{n\in \Z}$ is a Sato system with Tate module $M\ctensor_{R} R'$. 
	  \item If $R \to R' \to R''$ are ring homomorphisms, then there is a canonical isomorphism
	  	\[
		(M \ctensor_R R') \ctensor_{R'} R'' \simeq M \ctensor_R R''.
		\]
\end{enumerate}
\end{proposition}

\begin{proof}
\leavevmode
\begin{enumerate}
\item For $m \leq n$, the quotient $M^{n}/M^{m}$ is lfft, hence finite projective. Since the short exact sequence
	\[
	0 \to M^{m} \to M^{n} \to \faktor{M^{n}}{M^{m}} \to 0
	\]
splits, applying $- \ctensor_R R'$ preserves exactness (in particular, $(M^n\otimes_R R')/\operatorname{Im}(M^m\otimes_R R')\simeq (M^n/M^m)\otimes_R R'$ even when $R\to R'$ is not flat) and yields
\[
  0 \to M^{m} \ctensor_R R' \to M^{n} \ctensor_R R'
 \to (\faktor{M^{n}}{M^{m}}) \otimes_R R' \to 0,
\]
and the successive quotients $(M^{n}/M^{m}) \otimes_R R'$ are lfft over $R'$.  This verifies condition~(1) of \cref{def:sato-system} for $\{M^{n} \ctensor_R R'\}_{n\in \Z}$.

We claim that $M^{n} \ctensor_R R' \simeq \varprojlim_{k \leq n} (M^{n}/M^{k}) \otimes_R R'$. Indeed, since each $M^{n}/M^{k}$ is finite projective and $R'$ is discrete, $(M^{n}/M^{k}) \otimes_R R'$ is discrete, and the transition maps are surjective.  The inverse limit therefore computes the completion of $M^{n} \otimes_R R'$, which by \cref{def:sato-system}(2) for $\{M^{n}\}_{n\in \Z}$ is $M^{n} \ctensor_R R'$.  This proves condition~(2) of \cref{def:sato-system} and, thus, item~(1) of the statement follows.

\item Both $(M \ctensor_R R') \ctensor_{R'} R''$ and $M \ctensor_R R''$ identify, for each $m$, with $\varprojlim_{k \leq m}(M/M^{k}) \otimes_R R''$ via the canonical isomorphisms $(M/M^{k} \otimes_R R') \otimes_{R'} R'' \simeq M/M^{k} \otimes_R R''$  and taking the inverse limit.
\qedhere
\end{enumerate}
\end{proof}
\subsection{Sheaves of Tate modules}\label{sec:Tate-sheaves}
We now define sheaves of Tate modules by requiring affine-local presentations by Tate modules in the sense of \cref{sec:Tate-modules}. Let $S$ be a scheme. By a sheaf of linearly topologized $\O_S$-modules we mean a sheaf on the Zariski site of $S$ whose  module of sections on any open set is linearly topologized  and whose restriction morphisms are continuous. 

\begin{definition}\label{def:tate-sheaf}
Let $S$ be a scheme. A sheaf $\V$ of linearly topologized $\O_S$-modules is a
\emph{sheaf of Tate modules} if there exists a Zariski affine open cover $\{U_i\}_{i\in I}$ of $S$ such that the following conditions hold:
\begin{enumerate}
  \item for each $i\in I$, there is a  $\Gamma(U_i,\O_S)$-linear homeomorphism from the topological
  $\Gamma(U_i,\O_S)$-module $\Gamma(U_i,\V)$  to the Tate module
  associated to a Sato $\Gamma(U_i,\O_S)$-system;
  \item for every $i\in I$ and every affine open subscheme $V\subseteq U_i$,
  the restriction morphism induces a $\Gamma(V,\O_S)$-linear homeomorphism
  \[
 \Gamma(V,\V)
 \simeq
 \Gamma(U_i,\V)\ctensor_{\Gamma(U_i,\O_S)}\Gamma(V,\O_S).
  \]
\end{enumerate}
If, moreover, $\V$ is a sheaf of $\O_S$-algebras and the multiplication maps of sections over the $U_i$ are continuous for the corresponding linear topologies, then $\V$ is called a \emph{sheaf of Tate $\O_S$-algebras}.
\end{definition}

A sheaf of Tate modules need not be quasi-coherent as it is discussed below.

\begin{example}\label{ex:R((z))}
Let $R$ be a ring and let $S:=\Spec R$. 
We define sheaves \(R\pow\) and \(R\Lau\) on \(S\) by assigning
\(R_f\pow\) and \(R_f\Lau\), respectively, to each basic affine open
\(\Spec R_f\subseteq S\). The Tate \(R\)-module \(R\Lau\) is associated
with the Sato system \(\{z^{-n}R\pow\}_{n\in\mathbb Z}\). The affine construction of \cref{cor:M^n-yields-Tate-sheaf} shows that it defines a sheaf of Tate $\O_S$-algebras, denoted $\O_S\Lau$, whose sections on an affine open $V=\Spec A\subseteq S$ are
\[
  \Gamma(V,\O_S\Lau)=A\Lau.
\]
Similarly, for each $n\in\Z$, the Tate module $z^{-n}R\pow$ defines a sheaf of Tate modules, denoted $z^{-n}\O_S\pow$, with affine sections $z^{-n}A\pow$ on $V=\Spec A$.
\end{example}

\begin{theorem}
\label{thm:pullback-tate}
Let  $\V$ be a sheaf of Tate modules on $S$ and let $\{U_{i}\}_{i\in I}$ be a cover of $S$ as in \cref{def:tate-sheaf}. Let $f : T \to S$ be a morphism of schemes. Let $\B$ be the collection of affine open subsets $V \subseteq T$ such that $f(V) \subseteq U_i$ for some $i\in I$. For $i\in I$, set $R_i := \Gamma(U_i,\O_S)$ and $M_i := \Gamma(U_i,\V)$.

Then:
\begin{enumerate}
\item there exists a sheaf \(\mathcal F\) on \(T\), unique up to unique isomorphism,
together with compatible identifications
\[
\Gamma(V,\mathcal F)\simeq M_i\ctensor_{R_i}\Gamma(V,\O_T)
\]
for every \(V\in\mathcal B\) such that \(f(V)\subseteq U_i\);
\item $\F$ is a sheaf of Tate modules on $T$. If $\V$ is a sheaf of Tate $\O_S$-algebras, then $\mathcal F$ is a sheaf of Tate $\O_T$-algebras;
\item if, in addition,  $T$ is an open subscheme of $S$, then ${\F} \simeq \V\vert_{T}$,  where $\V\vert_{T}$ is the sheaf on $T$ defined by $\Gamma( V,  \V\vert_{T}) := \Gamma(V, \V)$ for $V\subseteq T$ an open subscheme.
\end{enumerate}
\end{theorem}

\begin{proof}
First, for each $i\in I$, we  construct a sheaf $\F_i$ on $T_i := f^{-1}(U_i)$. 

Let $V \subseteq T_i$ be affine. Define $\Gamma(V,\F_i) := M_i \ctensor_{R_i} \Gamma(V,\O_T)$. If $W \subseteq V \subseteq T_i$ are affine open subsets, then \cref{prop:base-change-sato}(2) gives a canonical isomorphism
\[
M_i \ctensor_{R_i} \Gamma(W,\O_T)
 \simeq
 (M_i \ctensor_{R_i} \Gamma(V,\O_T))
 \ctensor_{\Gamma(V,\O_T)} \Gamma(W,\O_T).
 \]
Moreover, by \cref{prop:base-change-sato}(1), $M_i \ctensor_{R_i} \Gamma(V,\O_T)$ is again a Tate module. Therefore the assignment $V \mapsto M_i \ctensor_{R_i} \Gamma(V,\O_T)$ on the affine open subsets of $T_i$ satisfies the same affine base-change condition as in \cref{def:tate-sheaf}. Since affine open subsets form a basis of the topology of $T_i$, from~\cite[\href{https://stacks.math.columbia.edu/tag/009H}{Section 009H}]{stacks-project} we obtain a unique sheaf $\F_i$ on $T_i$ with the prescribed sections on affine open subsets.

We next compare these sheaves on intersections. Fix $i,j\in I$ and set $T_{ij} := T_i \cap T_j = f^{-1}(U_i \cap U_j)$. Let $\C_{ij}$ be the family of affine open subsets $V \subseteq T_{ij}$ for which there exists an affine open $W \subseteq U_i \cap U_j$ such that $V\subseteq f^{-1}(W) \subseteq T_{ij}$. This is a basis of the topology of $T_{ij}$.
Let $V \in \C_{ij}$, and choose such a $W$. Since $W$ is affine and $W \subseteq U_i$, condition~(2) in \cref{def:tate-sheaf} gives a canonical linear homeomorphism $\Gamma(W,\V) \simeq M_i \ctensor_{R_i} \Gamma(W,\O_S)$. Likewise, $\Gamma(W,\V) \simeq M_j \ctensor_{R_j} \Gamma(W,\O_S)$. Applying \cref{prop:base-change-sato}(2) once more, we obtain canonical isomorphisms $\Gamma(V,\F_i)
 \simeq
 \Gamma(W,\V) \ctensor_{\Gamma(W,\O_S)} \Gamma(V,\O_T)
 \simeq
 \Gamma(V,\F_j)$. These isomorphisms are compatible with restrictions when \(V\) is replaced by a smaller affine open in $\C_{ij}$. Hence, by uniqueness of a sheaf from its restriction to a basis, they define an isomorphism $\varphi_{ij} : \F_i\vert_{T_{ij}} \xrightarrow{\sim}
\F_j\vert_{T_{ij}}$.

On triple intersections the cocycle condition holds, because on every affine open $V$ belonging to the obvious basis of $T_i \cap T_j \cap T_k$ the three isomorphisms factor through the same module $\Gamma(W,\V) \ctensor_{\Gamma(W,\O_S)} \Gamma(V,\O_T)$, where $W \subseteq U_i \cap U_j \cap U_k$ is affine and contains $f(V)$. Therefore the sheaves $\F_i$ glue to a sheaf $\F$ on $T$.

The local description shows that \(\mathcal F\) is a sheaf of Tate modules and proves uniqueness. The algebra statement is obtained by applying the same construction to the multiplication maps. If $f$ is the inclusion of an open subscheme, then the defining affine-local description agrees with the restriction of $\V$ to $T$, so $\mathcal F\simeq\V|_T$.
\end{proof}

\begin{corollary}\label{cor:M^n-yields-Tate-sheaf}
Let $R$ be a ring, let $S:=\Spec R$, and let $\{M^n\}_{n\in\Z}$ be a Sato $R$-system with associated Tate module $M$.
\begin{enumerate}
  \item The assignment
  \[
 V\longmapsto M\ctensor_R\Gamma(V,\O_S)
  \]
  on affine open subsets $V\subseteq S$ defines a sheaf of Tate modules on $S$,
  denoted by $\V$.
  \item For each $n\in\Z$, the assignment
  \[
 V\longmapsto M^n\ctensor_R\Gamma(V,\O_S)
  \]
  on affine open subsets $V\subseteq S$ defines a sheaf of Tate modules on $S$,
  denoted $\V^n$. Moreover, $\V^n$ is a subsheaf of   $\V$.
\end{enumerate}
\end{corollary}

\begin{remark}
Let $S$ be a scheme, let $\V$ be a sheaf of Tate modules on $S$, and let $\{U_i\}_{i\in I}$ be an affine open cover as in \cref{def:tate-sheaf}. For each $i$, choose a Sato system $\{M_i^n\}_{n\in\Z}$ whose associated Tate module is $\Gamma(U_i,\V)$. By \cref{cor:M^n-yields-Tate-sheaf}, each $M_i^n$ determines a sheaf of Tate modules $\V_i^n$ on $U_i$, and these sheaves form a filtration of $\V|_{U_i}$ satisfying
\[
  \V_i^n\subseteq \V_i^{n+1},
  \qquad
  \bigcap_n\V_i^n=0,
  \qquad
  \bigcup_n\V_i^n=\V|_{U_i}.
\]
Moreover, $\V|_{U_i}/\V_i^n$ is quasi-coherent and projective as an $\O_{U_i}$-module, and $\V_i^n/\V_i^m$ is lfft whenever $m\leq n$.

These local filtrations need not glue on $S$. Indeed, on intersections $U_i\cap U_j$ the two Sato systems may define equivalent Tate topologies without having identical lattices or compatible indices.
\end{remark}

\begin{definition}%
\label{def:pullback-tate}
Let $f\colon T\to S$ be a morphism of schemes, and let $\V$ be a sheaf of Tate modules on $S$. The \emph{pullback} of $\V$ along $f$ is the sheaf of Tate modules on $T$ constructed in \cref{thm:pullback-tate}. It is denoted by
\[
  \pb{f}\V,
\]
or, if $f$ is clear from the context, by $\widehat\V_T$. If $\V$ is a sheaf of Tate $\O_S$-algebras, then $\pb{f}\V$ is a sheaf of Tate $\O_T$-algebras.
\end{definition}

Pullback is functorial in the following sense. If $\V$ is a sheaf of Tate modules on $S$, and if $U\xrightarrow{\iota}T\xrightarrow{f}S$ are morphisms of schemes, then \cref{prop:base-change-sato,thm:pullback-tate} give a canonical identification
\[
  \pb{(f\circ\iota)}\V \simeq \pb{\iota}\bigl(\pb{f}\V\bigr).
\]
When the morphisms are clear from the context, this sheaf will also be denoted by $\widehat\V_U$.

\subsection{Sheaves of power series}

We now arrive at the notion of sheaves of power series which, when dealing with a family of curves, will play the role of the formal coordinate. Formal coordinates play a central role in the constructions of
Beilinson--Drinfeld (\cite[\S2.1.13--\S2.1.16, \S4.5]{Beilinson-Drinfeld}) and Frenkel--Ben-Zvi (\cite[\S6,\S17]{frenkel_benzvi}), where many objects are first defined
after choosing a coordinate on a formal disk and are then shown to be
independent of this choice by equivariance under the automorphism group of the
disk.  The present formalism isolates the corresponding geometric datum: a
formal coordinate is replaced by a Tate algebra, and changes of coordinate are
encoded by the stack \(\PS\) and its automorphism torsors.  This provides a
scheme-theoretic fpqc framework for the same type of coordinate-dependence
phenomenon over arbitrary base schemes.

\begin{definition}
\label{def:TA}
Let $S$ be a scheme. 

A \emph{sheaf of power series over $S$ (of rank $n$)} is a triple $(\V^0,\cA, \epsilon)$, where $\cA$ is a flat $\O_S$-algebra of finite presentation (and rank $n$),  $\V^0$ is a sheaf of Tate  $\cA$-algebras, $  \epsilon\colon \V^0\to \cA$, which is called augmentation, is a surjective homomorphism of $\cA$-algebras where these objects verify that the topology of $\V^0$ coincides with the $\ker\epsilon$-adic topology and  there exists an fpqc cover \(f:S'\to S\) and an isomorphism
\begin{equation}\label{eq:TA-locallytrivial}
\pb{f}\V^0 \simeq \cA\otimes_{\O_S} \O_{S'}\pow
\end{equation}
of sheaves of complete topological $f^*\cA$-algebras compatible with the augmentations $f^* \epsilon$ and $\epsilon_0$ (where $\epsilon_0(z)=0$).

A {\emph{morphism}} of sheaves of power series, $(g, \widetilde{g},g^{\#}):  (S',\V'^0,\cA', \epsilon')\to  (S,\V^0,\cA, \epsilon)$, is a morphism of schemes $g:S'\to S$ together with isomorphisms  $g^{\#}: \cA'\xrightarrow{\sim} g^* \cA$ of $\O_{S'}$-algebras and $\widetilde{g}: \V'^0\xrightarrow{\sim} \pb{g}\V^0$ of sheaves of complete topological $\cA'$-algebras compatible with the augmentations.

The resulting category, which is fibered over $\Sch$ by \cref{thm:pullback-tate} and \cref{def:pullback-tate}, will be denoted by \(\PS_n\). 
\end{definition}

\begin{proposition}\label{prop:PSn-stack}
The fibred category $\PS_n$ is a stack over $\Schfpqc$.
\end{proposition}

\begin{proof}
By construction, $\PS_n$ is a neutral gerbe over the fibred
category of flat, finitely presented $\O_S$-algebras, endowed with
the induced fpqc topology. Since the latter is an fpqc stack
\cite[Tags~0245, 02L2 and~02L0]{stacks-project}, the assertion
follows from
\cite[\href{https://stacks.math.columbia.edu/tag/09WX}{Tag~09WX}]{stacks-project}.
\end{proof}

By abuse of notation, we set $\PS := \PS_1$ and $\PS^{\times n}$ will denote the subcategory of $\PS_n$ consisting of  sheaves of power series of rank $n$, $(\V^0,\cA, \epsilon)$, which are  ordered $n$-tuples (equivalently, ordered products) of sheaves of power series of rank $1$ with $\cA= \prod_{i=1}^n\O_S$ and where morphisms $(g, \widetilde{g},g^{\#})$ satisfy $g^{\#}=\Id$  factorwise. For the sake of simplicity, an object $(\V^0,\cA, \epsilon)$ of $\PS^{\times n}$ will be called \emph{split} and denoted by $(\V^0, \epsilon)$.

\begin{lemma}
\label{lem:AutD-representable}
Let $\D:=\Spf\Z\pow$ be the formal disk.  Define a functor on $\Sch$ by
\begin{equation*}
  (\Aut\D)(S):=
  \Aut_{\PS(S)}
  (\O_S\pow,\epsilon_0),
\end{equation*}
that is, the automorphism group of $(\O_S\pow, \epsilon_0)$ as sheaf of power series over $S$.  Then the following assertions hold.
\begin{enumerate}
  \item For $S=\Spec R$, one has
  \[
 (\Aut\D)(S)
 =
 \left\{
  a_1z+a_2z^2+a_3z^3+\cdots
  \;\middle|\;
  a_1\in R^\times,\ a_i\in R\text{ for }i\geq 2
 \right\},
  \]
  with group law given by composition of formal power series.  \item The functor $\Aut\D$ is represented by the affine scheme
  \[
 \Spec \Z[a_1,a_1^{-1},a_2,a_3,\ldots].
  \]
  \item The functor $\Aut\D$ is an fpqc sheaf.

\end{enumerate}
\end{lemma}

\begin{proof}
Over any affine open subset $U=\Spec R\subseteq S$, by continuity in the $z$-adic topology, a continuous augmented $\O_U$-algebra endomorphism of $\O_U\pow$ is determined by the image of $z$, and by sheaf gluing this holds over an arbitrary scheme $S$. Compatibility with the augmentation forces this image to belong to $z\O_S\pow$. Conversely, every section
\[
 a_1z+a_2z^2+a_3z^3+\cdots\in \Gamma(S,z\O_S\pow)
\]
defines a continuous augmented $\O_S$-algebra endomorphism. Such an endomorphism is an automorphism if and only if $a_1\in\Gamma(S,\O_S)^\times$ (again checked over affine open subsets $U=\Spec R\subseteq S$ and glued). Therefore the functor of points is represented by $\Spec\Z[a_1,a_1^{-1},a_2,a_3,\ldots]$. Representable functors are fpqc sheaves, and the remaining assertions follow.
\end{proof}
We now define the following sheaves of groups on $\Schfpqc$.
\begin{enumerate}
  \item For $n\geq 1$, let $G_n$ be the sheaf sending a scheme $S$ to the
  group of augmented $\O_S$-algebra automorphisms of
  $\O_S\pow/(z^{n+1})$.
  \item Let 
  	\begin{equation}\label{eq:rhoAutDGm}
	\rho\colon\Aut\D\to G_1\simeq\GG_m
	\end{equation}
be the homomorphism sending  an automorphism to its linear coefficient, and let us define
  \[
 \AutpD:=\ker(\rho).
  \]
  \item Let $G_n^+$ be the image of the morphism $\AutpD\to G_n$.
\end{enumerate}

The morphism $\Aut\D\to G_n$ sends the automorphism determined by $\sum_{i\geq 1}a_i z^i$ to its truncation modulo $z^{n+1}$.  Thus, for $S=\Spec R$,
\[
  (\AutpD)(S)=
  \left\{
 z+a_2z^2+a_3z^3+\cdots
 \;\middle|\;
 a_i\in R\text{ for }i\geq 2
  \right\}.
\]
For integers $r\geq n\geq 1$, there are natural truncation morphisms $G_r\to G_n$, and similarly $G_r^+\to G_n^+$.

\begin{lemma}
\label{lem:AutD-structure}
As  sheaves of groups on $\Schfpqc$, the following claims hold.
\begin{enumerate}
  \item The exact sequence of sheaves of groups
  \[
 1\to \AutpD\xrightarrow{\iota}\Aut\D\xrightarrow{\rho}\GG_m\to 1
  \]
  splits.
  \item For every $n\geq 1$, one has
  \[
 \ker(G_{n+1}\to G_n)\simeq\GG_a,
 \qquad
 \ker(G_{n+1}^+\to G_n^+)\simeq\GG_a.
  \]
  \item The sheaves $\AutpD$, $G_n$, and $G_n^+$ are represented by affine
  $\Z$-schemes, and the morphisms $G_n\to\Spec\Z$ and
  $G_n^+\to\Spec\Z$ are fppf.
  \item $ \Aut\D\simeq\varprojlim_{n\geq 1}G_n$.
  \item $\AutpD\simeq\varprojlim_{n\geq 1}G_n^+$.
\end{enumerate}
\end{lemma}

\begin{proof}
For~(1), the homomorphism $\GG_m\to  \Aut\D$ given by $a\mapsto (z\mapsto a z)$, is a section of $\rho$.

For~(2), the kernel of $G_{n+1}\to G_n$ consists of automorphisms $z\mapsto z+bz^{n+1}\pmod{z^{n+2}} $ with $b\in\Gamma(S,\O_S)$.  Composition corresponds to addition of the coefficient $b$, giving an identification with $\GG_a$.  The same argument applies to $G_{n+1}^+\to G_n^+$.

For~(3), the coordinate description in the proof of \cref{lem:AutD-representable}(1) gives $\AutpD\simeq\Spec\Z[a_2,a_3,\ldots], $ while, for $n\geq 1$, $G_n\simeq\Spec\Z[a_1,a_1^{-1},a_2,\ldots,a_n]$, $  G_n^+\simeq\Spec\Z[a_2,\ldots,a_n], $ with the convention that $G_1^+=\Spec\Z$.  Hence $G_n\to\Spec\Z$ and $G_n^+\to\Spec\Z$ are fppf.

Assertions~(4) and~(5) follow from the fact that a formal power series is the inverse limit of its truncations modulo $z^{n+1}$.
\end{proof}

\begin{lemma}\label{lem:AutD-torsors-zariski-local}
Every fpqc \(\Aut\D\)-torsor is Zariski-locally trivial.
\end{lemma}

\begin{proof}
Let \(P\) be an fpqc \(\Aut\D\)-torsor over a scheme \(S\). We associate with  $P$  the inverse system $\{ P_n := P\times^{\Aut\D} G_{n}\}_{n\geq 1}$. 

We claim that for every $s\in S$, there is an affine open neighborhood $U\subseteq S$ of $s$, such that $P_n\vert_{U}$ is trivial for all $n\geq 1$. Indeed, from \cref{lem:AutD-structure}(2), there is an  exact sequence of pointed sets
	\[
	H_{\mathrm{fpqc}}^1(S, \GG_a ) \to   
	 H_{\mathrm{fpqc}}^1(S,  G_{n+1}) \to
	 H_{\mathrm{fpqc}}^1(S, G_{n}) 
	\]
for all $n\geq 1$. Since $G_1\simeq \GG_{m}$ is special, it holds that $H_{\mathrm{fpqc}}^1(S, G_{1}) = H_{\mathrm{Zar}}^1(S, G_{1})$ and, thus, we may find an affine open neighborhood $U\subseteq S$ of $s$, such that $P_1\vert_{U}$ is trivial. Replacing $S$ by $U$ in the above sequence and noting that $H_{\mathrm{fpqc}}^1(U,  \GG_a) = H_{\mathrm{Zar}}^1(U,  \GG_a)=0$ since $\GG_a$ is special and $U$ is affine, it follows that $P_2\vert_U$ is trivial. Furthermore,  a trivialization \(P_1|_U\simeq G_1\times U\) can be lifted to a
trivialization \(P_2|_U\simeq G_2\times U\). Proceeding recursively, we obtain a set of compatible trivializations of $P_n\vert_U$ for each $n\geq 1$. 

Now, using the canonical map $P\to P_n$, one obtains natural morphisms
	\[
	P\vert_U \to \varprojlim_{n\geq 1} P_n\vert_U 
	\simeq
	 \varprojlim_{n\geq 1} (G_n\times U)
	\simeq
	 (\varprojlim_{n\geq 1} G_n) \times U =
	 \Aut\D\times U,
	 \]
and the limit of these trivializations yields a trivialization of $P\vert_U$ as $\Aut\D$-torsor. This is a morphism of $\Aut\D$-torsors and, thus, it is an isomorphism. The claim follows. 
\end{proof}

We regard categories fibered in groupoids over \(\mathrm{Sch}\) as forming a
\((2,1)\)-category, with \(1\)-morphisms the functors over \(\mathrm{Sch}\)
and \(2\)-morphisms the natural isomorphisms. All fiber products and limits
below are understood as \(2\)-fiber products and \(2\)-limits in this
\((2,1)\)-category. For a group object $G$ over a site,  \(\Tors(G)\) denotes the fpqc stack of \(G\)-torsors. 

\begin{corollary}\leavevmode
\label{cor:AutD-torsors-limGn-torsors}
There are isomorphisms of categories as follows:
\begin{enumerate}
\item $\Tors(\Aut\D) \overset{\sim}{=} \varprojlim_{n} \Tors(G_{n})$.
\item $\Tors(\AutpD)  \overset{\sim}{=} \varprojlim_{n} \Tors(G^{+}_{n})$.
\end{enumerate}
\end{corollary}
\begin{proof}
The quotient map $\Aut \D\to G_n$ induces a map of stacks $\Tors(\Aut\D) \to \Tors(G_{n})$ and, thus, $\Tors(\Aut\D) \to \varprojlim_{n} \Tors(G_{n})$. Indeed, over objects this is the construction of the previous proof, namely, {an} $\Aut\D$-torsor $P$ is mapped to the inverse system $\{ P_n := P\times^{\Aut\D} G_{n}\}_{n\geq 1}$. 
Conversely, let \(\{P_n\}_{n\geq 1}\) be an inverse system of torsors over a scheme $S$; i.e. there is a set of compatible isomorphisms $P_n \simeq P_{n+1}\times^{G_{n+1}} G_{n}$ for all $n\geq 1$. Since \(G_n\) is affine over \(\Spec\mathbb Z\), fpqc descent for affine schemes shows that \(P_n\) is affine over \(S\). Since $G_1\simeq \GG_{m}$ is special, we may find $\{U_i\}_{i\in I}$, a cover of $S$ by affine open subsets, such that $P_1\vert_{U_i}\simeq G_1\times U_i$. Arguing as in the proof of \cref{lem:AutD-torsors-zariski-local}, there is a compatible set of isomorphisms $P_n\vert_{U_i}\simeq G_n\times U_i$ for all $n\geq 1$. Now, we construct a scheme $P$ by gluing $\{\Aut\D\times U_i\}_{i\in I}$ via the identifications
\begin{equation*}
\begin{split}
( \Aut\D\times U_i)\vert_{U_i\cap U_j} & \simeq
( (\varprojlim_{n} G_n) \times U_i)\vert_{U_i\cap U_j} 
\simeq
(\varprojlim_{n} P_n\vert_{U_i})\vert_{U_i\cap U_j} \\
&\simeq (\varprojlim_{n} P_n\vert_{U_j})\vert_{U_i\cap U_j} 
\simeq
( (\varprojlim_{n} G_n) \times U_j)\vert_{U_i\cap U_j}\\
& \simeq
( \Aut\D\times U_j)\vert_{U_i\cap U_j}.
\end{split}
\end{equation*}
It is clear that $P$ is {an} $\Aut\D$-torsor. 
It is straightforward to show that the two constructions define functors which are inverse of each other and fully faithful on morphisms. The case of $\AutpD$ is similar.
\end{proof}

\begin{theorem}\label{thm:TA-torsors}
There is a canonical adjoint equivalence of categories fibered in groupoids on \(\Sch_{\mathrm{fpqc}}\)
\[
  \PS^{\times n}\simeq \Tors(\prod^{n} \Aut\D),
\]
In particular, 	
	\[
	\left\{
	\text{\normalfont  isomorphism classes of objects of } \PS^{\times n}
	\right\}%
	\simeq 
	H_{\mathrm{fpqc}}^{1}(S, \prod^{n}\Aut \D).
	\]
\end{theorem}
\begin{proof}
It suffices to show the case $n=1$. For \((\V^0,\epsilon)\) a sheaf of power series over \(S\), {a morphism $g\colon T\to S$,} and $\I:=\ker\epsilon_T$ {(where $(\wV^0_T,\epsilon_T):=(\pb{g}\V^0,g^*\epsilon)$ denotes the pullback along $g\colon T\to S$)}, the presheaf
\[
\begin{split}
(g\colon T\to S) \longmapsto & 
\Isom_{\PS(T)} \bigl( (\O_T\pow,\epsilon_0), (\wV^0_{T},\epsilon_{T}) \bigr)
= 
\\
& \varprojlim_n \Isom_{\mathrm{\text{aug. top. $\O_T$-alg.}}}
\left(
 \O_T[z]/(z^{n+1}),
 \V^0_T/\mathcal I_T^{n+1}
\right),
\end{split}
\]
is fpqc-locally nonempty, and \(\Aut \D\) acts {on the right} simply transitively by precomposition {($\alpha \cdot \sigma := \alpha \circ \sigma$)}. Conversely, given $P$, a right fpqc \(\Aut\D\)-torsor over \(S\), define
\[ \V_P^0 = \varprojlim_n \left( P\times^{\Aut \D} \O_S[z]/(z^{n+1}) \right){,} \]
{where $P\times^{\Aut\D} \O_S[z]/(z^{n+1})$ denotes the sheaf on $S_{\mathrm{Zar}}$ associated to the contracted product (which is locally free of rank $n+1$ since $P$ is Zariski-locally trivial by \cref{lem:AutD-torsors-zariski-local}) and} $\Aut\D$ acts on the left on $\O_S[z]/(z^{n+1})$ by ring automorphisms ($(p\cdot \sigma, f) \sim (p, \sigma(f))$).
The action at level \(n\) factors through \(G_n\). Each finite-level algebra descends fpqc-locally, and the inverse limit is complete. Since \(P\) is Zariski locally trivial by \cref{lem:AutD-torsors-zariski-local}, the resulting algebra is \(\O_S\pow\) and, thus, $\V_P^0$ is a sheaf of Tate algebras. Sending $z$ to $0$ induces compatible $G_n$-invariant maps $P\times^{\Aut \D} \O_S[z]/(z^{n+1})\to P\times^{\Aut \D} \O_S\simeq \O_S$ and, thus, an augmentation $\epsilon: \V_P^0 \to \O_S$. 
The evaluation map
\[ {\Isom}(\O_S\pow,\V^0) \times^{\Aut \D} \O_S\pow \longrightarrow \V^0{, \qquad [\alpha, f] \longmapsto \alpha(f),} \]
is an isomorphism because it is so after an fpqc cover. This proves that the two constructions are quasi-inverse.
The final statement follows from the interpretation of
\(H^1_{\mathrm{fpqc}}(S,\Aut\D)\) as the pointed set of isomorphism classes
of fpqc \(\Aut\D\)-torsors.
\end{proof}

Every fpqc form of \((\O_S\pow,\epsilon_0)\) is already Zariski-locally isomorphic to \((\O_S\pow,\epsilon_0)\). Consequently, the fpqc-local and Zariski-local definitions of \(\PS^{\times n}\) determine equivalent categories fibered in groupoids.

\begin{remark}
\label{rem:TA-stack}
The category $\PS^{\times n}$ is a stack in groupoids over $\Schfpqc$, it  is a neutral gerbe, \(\prod^{n}(\Z\pow,\epsilon_0)\) is a neutral object whose sheaf of automorphisms is  \(\prod^{n}\Aut\D\). Thus, there is an equivalence of stacks $\PS^{\times n} \simeq B (\prod^{n} \Aut\D) $. 
\end{remark}

\begin{example}[The sheaf of power series associated to a line bundle]\label{ex:SymL-Tate-algebra}
Now, we generalize Example~\ref{ex:R((z))} to exhibit  examples of sheaves of power series. Let $\L$ be an invertible sheaf on a scheme $S$.  Consider the sheaf of $\O_{S}$-algebras
\[
\V^{0}:= 
  \widehat{\Sym_{\O_{S}}\L}  =
  \widehat{\mathop{\oplus}_{k\geq 0} \L^{\otimes k} } :=
  \varprojlim_{\ell\geq 0}\big( \bigoplus_{0\leq k\leq \ell}\L^{\otimes k}\big)
\]
and let $  \epsilon\colon \V^0\to  \O_S$ be the projection onto the factor $\L^{\otimes 0}=\O_S$.  The sheaf of Tate algebras associated to $(\V^0,\epsilon)$ is
\begin{equation*}
  \V :=\varinjlim_{n\in\Z}\V^n,
  \qquad
  \V^n:=\L^{\otimes(-n)}\otimes\V^0.
\end{equation*}
As an ideal of \(\V^0\), \(\I=\ker(\epsilon)\) is locally principal,
generated by a non-zero-divisor. Equivalently, it is locally free of rank
\(1\) as a \(\V^0\)-module. Thus, \(\V\) may be described locally as the localization obtained by
inverting a local generator of \(\I=\ker(\epsilon)\). This description is independent of the
choice of generator.  Then $(\V^0, \epsilon)$ is a sheaf of power series. 
\end{example}

We finish this section with a couple of results which describe explicitly the isomorphism classes  of sheaves of power series  on some cases.  

\begin{proposition}\label{prop:Tate-algebra-splitting-criterion}
Let \(S\) be a scheme, and let \((\V^0,\epsilon)\) be a sheaf of power series of rank $1$ over \(S\).
Set \(\I:=\ker(\epsilon)\) and \(\L:=\I/\I^2\).  Then \(\L\) is an invertible
\(\O_S\)-module.

Assume, in addition, that $  H^1(S,\N)=0$ for every $\N\in\Pic(S)$. Then there exists an isomorphism of sheaves of power series 
\[
  (\V^0,\epsilon)
  \simeq
  (\widehat{\Sym_{\O_S}}\L,\epsilon_0).
\]
Consequently, under this hypothesis, \cref{thm:TA-torsors} implies that the assignment $ (\V^0,\epsilon)\mapsto \I/\I^2$ 
induces a bijection 
	 \begin{equation}
	\label{eq:classification-Tate-algebras}
	\faktor{\left\{
	\text{\normalfont sheaves of power series  of rank $1$ over $S$} 
	\right\}}
	{\text{\normalfont isom}}
	\simeq 
	\Pic(S).
	\end{equation}
\end{proposition}

\begin{proof}
We proceed in three steps. 
\begin{enumerate}
\item 
Recall that $(\V^0,\epsilon)$ is Zariski-locally isomorphic to $(\O_S\pow,\epsilon_0)$ and thus $\I/\I^2$ is locally isomorphic to $z\O_S\pow / z^2 \O_S\pow\simeq \O_S$ and, thus, $\L$ is locally free of rank $1$. 

\noindent By \cref{thm:TA-torsors}, isomorphism classes of sheaves of power series  over $S$ are in bijection with $H_{\mathrm{fpqc}}^1(S,\Aut\D)$. Further, by \cref{lem:AutD-structure}(1), there is a canonical map
	\begin{equation*}%
	H_{\mathrm{fpqc}}^{1}(S, \Aut \D) \xrightarrow{\rho_{*}^{1} } 
	H_{\mathrm{fpqc}}^{1}(S, \GG_{m})
	\simeq H_{\mathrm{Zar}}^{1}(S, \GG_{m}) \simeq \Pic(S)
	\end{equation*}
which, by \cref{thm:TA-torsors} and~\eqref{eq:rhoAutDGm}, sends a sheaf of power series to its linear part; that is, $(\V^0,\epsilon)$ is mapped to $\L=\I/\I^2$.

\item 
By (1) we know that \((\V^0,\epsilon)\) and
\((\widehat{\Sym_{\O_{S}}}\L,\epsilon_0)\) have the same image
in \(H_{\mathrm{fpqc}}^1(S,\mathbb G_m)\), let $\{a_{ij}\}_{i,j\in I}$ denote this image. The exact sequence of \cref{lem:AutD-structure}(1) yields the following exact
sequence of pointed sets  (\cite[Chp. III, \S3.4]{Giraud})
	\begin{equation*}
	 H_{\mathrm{fpqc}}^1(S, \AutpD) \to   
	 H_{\mathrm{fpqc}}^1(S,  \Aut \D)  \xrightarrow{\rho_{*}^{1}} H_{\mathrm{fpqc}}^1(S, \GG_{m})
	 \end{equation*}
where $\rho_{*}^{1}$ is surjective since $\rho$ has a section. Let $P$ be the $\Aut\D$-torsor defined by $\{a_{ij}\}_{i,j\in I}$ and denote the twist by $P$ with the prefix $P$. Then, we may twist the exact sequence of \cref{lem:AutD-structure}(1) by $P$ and, by~\cite[Chp. III, \S3.3.5]{Giraud}, we get a commutative diagram
	\begin{equation*}%
	\hspace{0.5cm}
	\begin{tikzcd}
	H_{\mathrm{fpqc}}^1(S, \AutpD)  \arrow[r] &  
	 H_{\mathrm{fpqc}}^1(S,  \Aut \D)   \arrow[r, "\rho_{*}^{1}"] \arrow[d, "\wr"']  & 
	H_{\mathrm{fpqc}}^1(S, \GG_{m}) \arrow[d, "\wr"',"\theta"] 
	 \\
	H_{\mathrm{fpqc}}^1(S, \prescript{}{P}{\AutpD})   \arrow[r] &  
	H_{\mathrm{fpqc}}^1(S,  \prescript{}{P}{\Aut \D})   \arrow[r, "\prescript{}{P}{\rho_{*}^{1}}"'] & 
	 H_{\mathrm{fpqc}}^1(S, \prescript{}{P}{\GG_{m}}).
	\end{tikzcd}
	\end{equation*}
where $\theta( \{a_{ij}\} ) = \ast$ (the distinguished element, which corresponds to the trivial cocycle). Hence, it suffices to show that $H_{\mathrm{fpqc}}^1(S, \prescript{}{P}{\AutpD}) =\{\ast\} $.

\cref{lem:AutD-structure}(5) says that $\AutpD\simeq\varprojlim_{n\geq 1}G_n^+$ and, twisting by $P$, one gets 
\[
	\prescript{}{P}\AutpD\simeq\varprojlim_{n\geq 1}\prescript{}{P}G_n^+.
\]
Accordingly, it is enough to show that $H_{\mathrm{fpqc}}^1(S, \prescript{}{P}G_n^+)=\{\ast\} $ for all $n\geq 1$. We proceed by induction. The case $n=1$ is trivial since $G_1^+=\{1\}$. By \cref{lem:AutD-structure}(2), there is an exact sequence of sheaves of groups
\[
0
\longrightarrow
\GG_a
\longrightarrow
G^{+}_{n+1}
\longrightarrow
G^{+}_n
\longrightarrow
0,
\qquad\forall   n\geq 1
\]
Since
the kernel of \(G^{+}_{n+1} \to G^{+}_n\) records the coefficient of
the term of degree \(n+1\), after  twisting by $P$, we get
\[
0
\longrightarrow
\prescript{}{P}\GG_a
\longrightarrow
\prescript{}{P}G^{+}_{n+1}
\longrightarrow
\prescript{}{P}G^{+}_n
\longrightarrow
0, 
\qquad\forall   n\geq 1.
\]
Thus, 
	\[
	H_{\mathrm{fpqc}}^1(S, \prescript{}{P}\GG_a ) \to   
	 H_{\mathrm{fpqc}}^1(S,  \prescript{}{P}G^{+}_{n+1}) \to
	 H_{\mathrm{fpqc}}^1(S, \prescript{}{P}G^{+}_{n}) 
	\]
Note that $\prescript{}{P}\GG_a$ is additive,  the term on the left is equal to $H^1(S, \N_{n})$ for an invertible sheaf $\N_{n}\in\Pic(S)$ attached to the additive group $\prescript{}{P}\GG_a$ and, thus, this term vanishes by hypothesis.  Induction
on \(n\), followed by passage to the inverse limit over the truncation level (\cref{cor:AutD-torsors-limGn-torsors}),
shows that $H_{\mathrm{fpqc}}^1(S,\prescript{}{P}{\AutpD})=\{\ast\}$. Thus \((\V^0,\epsilon)\) is isomorphic to $  (\widehat{\Sym_{\O_S}}\L,\epsilon_0)$. The isomorphism is not canonical, since it depends on choices made in the
successive liftings.
\item This follows immediately from (2). Explicitly, a sheaf of power series $(\V^0,\epsilon)$ is sent to $\L$ (as defined in the statement) and, conversely, an invertible sheaf $\L$ defines the sheaf of power series $(\widehat{\Sym_{\O_S}}\L,\epsilon_0)$ as in \cref{ex:SymL-Tate-algebra}.
\qedhere 
\end{enumerate}
\end{proof}

\begin{remark}
The vanishing hypothesis of \cref{prop:Tate-algebra-splitting-criterion} holds, for example, when \(S\) is affine.  It also holds
for \(S=\mathbb P^n_{\Bbbk}\) with \(n\geq 2\) and \(\Bbbk\) a field, since
\(H^1(\mathbb P^n_{\Bbbk},\O(m))=0\) for all \(m\in\mathbb Z\).  If
\(\Pic(S)=0\), the hypothesis reduces to the vanishing of \(H^1(S,\O_S)\).
\end{remark}

\begin{remark}\label{rem:VattachedtoV0Aepsilon}
Let us give a construction related to \cref{ex:SymL-Tate-algebra} and \cref{prop:Tate-algebra-splitting-criterion}. Let $(\V^0, \cA, \epsilon)$ be a sheaf of power series of rank $n$ over $S$. Then, one has that $\cA=\V^0/\ker\epsilon$ and that  $\ker\epsilon / (\ker\epsilon)^2$ is an invertible sheaf of $\cA$-modules. Hence, locally on $S$, we may choose $v\in \V^0$ generating $\ker\epsilon$ as $\V^0$-module.  Since $v^{-n} \cA\vert_S\otimes_{\cA\vert_S} \V^0\vert_S$ does not depend on the choice of $v$, it yields a sheaf of Tate $\cA$-modules, $\V^{n}$.  We define
	\[
	\V := \varinjlim_{n\in \Z} \V^{n}
	\]
which is a sheaf of Tate $\cA$-algebras where the product fulfills $\V^n \cdot \V^m\subseteq \V^{n+m}$. Finally, note that, fpqc locally on $S$ (and Zariski locally over any open subset where $\ker\epsilon/(\ker\epsilon)^2$ is a free $\cA$-module), after choosing a generator of $\L$, $\V^0$ and $\V$ are identified with $\cA\pow$ and $\cA\Lau$ respectively. 
\end{remark}

\begin{proposition}\label{prop:Tate-algebra-P1Z}
The set of isomorphism classes of sheaves of power series of rank $1$  over $\P^1_{\Z}$ is parametrized by the double quotient
	 \begin{equation*}
	\Aut \Z[\lambda]\pow \backslash  \Aut \Z[\lambda,\lambda^{-1} ]\pow / 
	\Aut \Z[\lambda^{-1}]\pow
	\end{equation*}
where the left subgroup acts by  pre-composition and the right one by  post-composition. 
\end{proposition}
\begin{proof}
We write $\P^1_{\Z}$ as the gluing of the affine lines $U_0:= \Spec \Z[\lambda]$ and $U_{\infty}:= \Spec\Z[\lambda^{-1}]$ along $\Spec\Z[\lambda, \lambda^{-1}]$. Since $\Pic U_0 = \Pic U_{\infty}=0$, {\cref{prop:Tate-algebra-splitting-criterion} (specifically~\eqref{eq:classification-Tate-algebras})} imply that a sheaf of power series over $\P^1_{\Z}$ is obtained, up to isomorphisms, by gluing the trivial sheaves of power series on $U_0$ and $U_{\infty}$ along its intersection. 
Let us consider the trivial sheaves of power series on these affine open subsets, that is, $(\O_{U_{0}}\pow, \epsilon_{0})$ and $(\O_{U_{\infty}}\pow, \epsilon_{0})$. On the intersection, set the isomorphism
\[
\begin{aligned}
(\O_{U_{0}}\pow\vert_{U_0\cap U_{\infty}}, \epsilon_{0}) & \to (\O_{U_{\infty}}\pow\vert_{U_0\cap U_{\infty}}, \epsilon_{0})
\\
z & \mapsto 
a_1 z + \sum_{i\geq 2} a_{i} z^{i}
\end{aligned}
\]
where $a_{i}\in \Z[\lambda, \lambda^{-1}]$ for $i\geq 2$ and $a_1$ is invertible, that is, $a_1= \lambda^n$ for some $n\in \Z$ (note that $z\mapsto \pm z$ is a global automorphism). Clearly, this commutes with the augmentations and, thus, it defines a sheaf of power series $(\V^0, \epsilon)$ on $\P^1_{\Z}$. 
Regarding the map $z\mapsto a_1 z + \sum_{i\geq 2} a_{i} z^{i}$ as an automorphism of $\Z[\lambda,\lambda^{-1} ]\Lau$, the result follows straightforwardly. Note the associated invertible sheaf is $\O_{\P^1_{\Z}}(-n)$, where $a_1=\lambda^n$.
\end{proof}

\begin{remark}
In the previous construction, if \(a_1=\lambda^n\) with \(n\leq 0\) and
\(a_i/a_1\in\mathbb Z[\lambda^{-1}]\) for all \(i\geq 2\), then, after composing with an automorphism of $(\O_{U_{\infty}}\pow, \epsilon_{0})$, we obtain that $(\V^0, \epsilon)$ is isomorphic to $(\widehat{\Sym_{\O_{\P^1_{\Z}}}} \O_{\P^1_{\Z}}(-n), \epsilon_0)$. However, for arbitrary $\{a_i\}_{i\geq 1}$ this need not be the case. 
\end{remark}

\section{Pointed and rigidified curves}\label{sec:curves}

\subsection{Pointed curves}\label{sec:Pointed-Curves}

Our next definition closely follows  the one given in~\cite[Situation \href{https://stacks.math.columbia.edu/tag/0D4Z}{0D4Z}]{stacks-project}.

\begin{definition}
\label{def:fam-pointed-curves}
Let $r\geq 1$ be an integer. A family of $r$-pointed curves is a tuple $(X,S,\pi,D)$ satisfying the following conditions:
\begin{enumerate}\setcounter{enumi}{-1}
 \item $S$ is a scheme.
 \item $X$ is an algebraic space and
 \(\pi:X\to S\) is proper, flat, and of finite presentation.
 \item For every point $s\in S$, the fiber
 \[
 X_s:=X\times_S\Spec\Bbbk(s)
 \]
 is geometrically reduced and geometrically connected of dimension $1$.
 \item $D=\{D_1,\dots, D_r\}$ is an ordered $r$-tuple of pairwise disjoint effective Cartier divisors, such that
 	\begin{itemize} 
		\item $D_i\subseteq \Xsm$ for all $i$, where  \(\Xsm\subseteq X\) denotes the smooth locus of \(\pi\). 
 		\item the composite morphism \(D_i\hookrightarrow X\xrightarrow{\pi}S\)  is an isomorphism for all $i$.
  		\item for every $s\in S$ and every irreducible component of the geometric fiber $X_s$, there exists  $i\in \{1,\dots, r\}$ such that $D_{i,s}$ lies in that irreducible component. 
	\end{itemize}
\end{enumerate}
\end{definition}

We write again $D$ for the effective Cartier divisor $D_1+\dots + D_r$.

\begin{proposition}
\label{prop:curve-alg-space}
Let $(X,S,\pi,D)$ be a family of $r$-pointed curves. Then \(\O_X(D)\) is
\(\pi\)-relatively ample. In particular, \(X\) is a scheme and  \(\pi\) is
 locally projective.
\end{proposition}
\begin{proof}
Let \(\bar s:\Spec \Bbbk\to S\) be a geometric point. Then
\(X_{\bar s}\) is a proper algebraic space of dimension
\(1\) over \(\Bbbk\). Hence \(X_{\bar s}\) is a scheme, since a proper one-dimensional algebraic
space over a field is a scheme. {Since $X_{\bar s}$ is proper and reduced of dimension $1$ and $D_{\bar s}\subset X_{\bar s}^{\mathrm{sm}}$ is an effective Cartier divisor meeting every irreducible component of $X_{\bar s}$, the invertible sheaf $\O_{X_{\bar s}}(D_{\bar s})$ has strictly positive degree on each irreducible component and is therefore ample (\cite[\href{https://stacks.math.columbia.edu/tag/0B5Y}{Lemma 0B5Y}]{stacks-project}).}
Set \(\L:=\O_X(D)\). Since \(\pi\) is proper, there is an open subspace \(V\subseteq S\) characterized by the following property: a morphism
\(T\to S\) factors through \(V\) if and only if \(\L_T\) is relatively ample on \(X_T/T\) (see
\cite[\href{https://stacks.math.columbia.edu/tag/0D3D}{Lemma 0D3D}]{stacks-project}). Since \(V\subseteq S\) is open and contains every geometric point of \(S\),
we have \(V=S\), and \(\L\) is \(\pi\)-relatively ample.
Since \(S\) is a scheme and \(X\) admits a relatively ample invertible sheaf over \(S\), it follows that \(X\) is a scheme; see
\cite[\href{https://stacks.math.columbia.edu/tag/0D32}{Lemma 0D32}]{stacks-project}.
Finally, \cite[\href{https://stacks.math.columbia.edu/tag/0B5N}{Lemma 0B5N}]{stacks-project} implies that \(\pi\) is locally projective.
\end{proof}

\begin{remark}
\leavevmode
\begin{enumerate}
\item By \cref{prop:curve-alg-space}, we may and will regard $X$ as a scheme. Moreover, condition (3) says that \(D_i\) is the image of a section \(\sigma_i:S\to \Xsm\) of \(\pi\) obtained by composing the inverse of $D_i\xrightarrow{\sim} S$ with the inclusion $D_i\hookrightarrow X$.
 \item A proper morphism is of finite presentation if and only if it is
 locally of finite presentation. Indeed, a proper morphism is universally
 closed and separated; in particular it is quasi-compact and
 quasi-separated.
 \item If $S$ is locally noetherian, the “finite presentation” part of condition (1) is redundant (\cite[\href{https://stacks.math.columbia.edu/tag/01TX}{Lemma 01TX}]{stacks-project}).
\end{enumerate}
\end{remark}

The following  fact will be used repeatedly.

\begin{proposition}
\label{prop:pointed-curves-base-change}
Let $(X,S,\pi,D)$ be a family of $r$-pointed curves, and let \(f:T\to S\) be a morphism of schemes. Then
\[
 (X_T,T,\pi_T,D_T)
 :=(X\times_S T,T,\pi_T,D\times_S T)
\]
is again a family of $r$-pointed curves.
\end{proposition}
\begin{proof}
Properness, flatness, and finite presentation are stable under base change. For a point \(t\in T\), the fiber of \(\pi_T\) over \(t\) is obtained from the fiber of \(\pi\) over the image of \(t\) by extension of
residue fields; hence it is geometrically reduced and geometrically connected of dimension \(1\).
The smooth locus is stable under base change, so \((D_i)_T\subseteq \Xsm_T\). Moreover, since \(D_i\to S\) is an isomorphism, \((D_i)_T\to T\) is an isomorphism. {In addition}, \((D_i)_T\subseteq X_T\) is an effective Cartier divisor. Indeed, the ideal of \(D_i\) is invertible, and the exact sequence
\[
 0\longrightarrow \O_X(-D_i)
 \longrightarrow \O_X
 \longrightarrow \O_{D_i}
 \longrightarrow 0
\]
remains exact after base change because \(\O_{D_i}\simeq \O_S\) is flat over \(S\). Thus the ideal of \((D_i)_T\) is the pullback of
\(\O_X(-D_i)\), and is invertible. {Furthermore, $(D_i)_T\cap (D_j)_T=(D_i\cap D_j)_T=\emptyset$ for $i\neq j$, and for every geometric point $\bar t\to T$ lying over $\bar s\to S$, every irreducible component of $(X_T)_{\bar t}\simeq X_{\bar s}\times_{\kappa(\bar s)}\kappa(\bar t)$ meets at least one $(D_i)_{T,\bar t}$ (\cite[\href{https://stacks.math.columbia.edu/tag/038I}{Lemma 038I}]{stacks-project}).}
\end{proof}

\subsection{Rigidified curves}

Let \((X,S,\pi,D)\) be a family of $r$-pointed curves, and let
\(\iota:D\hookrightarrow X\) denote the inclusion. For \(n\in\mathbb Z\) we set
\begin{equation*}%
  \wpi \O_X(nD)
  :=
  \varprojlim_{k\leq n}
  \pi_*\left(\O_X(nD)/\O_X(kD)\right).
\end{equation*}
We let $  \epsilon_D:\wpi\O_X  \to   \pi_*(\O_X/\O_X(-D))  \simeq  \pi_*\O_D  \simeq \prod^r   \O_S$ be the projection to the quotient corresponding to \(k=-1\).

\begin{theorem}\label{thm:pointed-curve-yields-power-series}
Let \((X,S,\pi,D)\) be a family of $r$-pointed curves.  Set 
\[
  \V_X^n:=\wpi \O_X(nD),
  \qquad
  \V_X:=\varinjlim_{n\in\mathbb Z}\V_X^n.
\]
 
The following assertions hold.
\begin{enumerate}
  \item The sheaves \( \{ \V_X^n=\widehat\pi_*\O_X(nD) \}_{n \in\mathbb Z} \) form a
  Sato system of sheaves of topological \(\O_S\)-modules, and
  \(\V_X=\varinjlim_n\V_X^n\) is the associated sheaf of Tate
  \(\O_S\)-modules.
  \item The sheaves \(\V_X^0\) and \(\V_X\) are sheaves of topological
  \(\O_S\)-algebras.
  \item \((\V_X^0 = \widehat\pi_*\O_X,\epsilon_D)\) is an object of $\PS^{\times r}(S)$  and  the associated sheaf \(\ker(\epsilon_D)/\ker(\epsilon_D)^2\)
is canonically identified with
\[
\oplus_{i=1}^r  \pi_*\iota^*\O_X(-D_i).
\]
   \item The formation of \(\V_X^n\), \(\V_X\), and
  \((\V_X^0,\epsilon_D)\) commutes with arbitrary base change.
\end{enumerate}
\end{theorem}
\begin{proof}
Note that it suffices to check the case $r=1${, since the divisors $D_1,\dots,D_r$ are pairwise disjoint and hence $\O_X(nD)/\O_X(kD)\simeq \bigoplus_{i=1}^r \O_X(nD_i)/\O_X(kD_i)$ canonically for all $k\leq n$}. The assertions are local on \(S\), so we may work on an affine open
\(U=\Spec A\subseteq S\). For simplicity, we write \(X_U\) again as \(X\).
\begin{enumerate}
\item
Let \(k\leq m\leq n\). The sequence
\begin{multline*}
 0\to \O_X(mD)/\O_X(kD)
 \to \O_X(nD)/\O_X(kD)\to {} \\
 \to \O_X(nD)/\O_X(mD)\to 0
\end{multline*}
is exact, and all terms are supported on \(D\). Since \(D\simeq S\), pushforward by \(\pi\) is exact on sheaves supported on \(D\). Hence
\begin{multline*}
 0\to \pi_*\bigl(\O_X(mD)/\O_X(kD)\bigr)
 \to \pi_*\bigl(\O_X(nD)/\O_X(kD)\bigr)\to {} \\
 \to \pi_*\bigl(\O_X(nD)/\O_X(mD)\bigr)\to 0
\end{multline*}
is exact. The quotient \(\O_X(nD)/\O_X(mD)\) has a finite filtration whose graded pieces are
\[
 \O_X(jD)/\O_X((j-1)D)
 \simeq
 \iota_*\iota^*\O_X(jD),
 \qquad m<j\leq n.
\]
After pushforward to \(S\), these graded pieces are invertible sheaves, so \(\pi_*\bigl(\O_X(nD)/\O_X(mD)\bigr)\) is lfft. {For any affine open subscheme \(V\subseteq U\), taking sections \(\Gamma(V,-)\) is exact on quasi-coherent sheaves and the transition maps in the inverse systems over \(k\leq m\) are surjective, so passing to \(\varprojlim_{k\leq m}\) is exact and yields}
\[
 0\to \Gamma(V,\V_X^m)\to \Gamma(V,\V_X^n)\to
 \Gamma\bigl(V,\pi_*\bigl(\O_X(nD)/\O_X(mD)\bigr)\bigr)\to 0.
\]
{Since affine open subsets form a basis of the topology, we obtain the exact sequence of sheaves}
\begin{equation*}
 0\to \V_X^m\to \V_X^n\to
 \pi_*\bigl(\O_X(nD)/\O_X(mD)\bigr)\to 0,
\end{equation*}
{and taking \(V=U\) recovers the exact sequence of global sections on \(U\).}
It follows that the quotients
\(\Gamma(U,\V_X^n)/\Gamma(U,\V_X^m)\) are finite projective \(A\)-modules. Moreover, by construction,
\[
 \Gamma(U,\V_X^n)
 \simeq
 \varprojlim_{k\leq n}
 \Gamma(U,\V_X^n)/\Gamma(U,\V_X^k),
\]
so each \(\Gamma(U,\V_X^n)\) is complete and separated. Hence
\(\{\Gamma(U,\V_X^n)\}_{n\in\mathbb Z}\) is a Sato system, and
\(\Gamma(U,\V_X)=\varinjlim_n\Gamma(U,\V_X^n)\) is its associated Tate module. 
\item
The multiplication maps
\[
 \O_X(mD)\otimes_{\O_X}\O_X(nD)\longrightarrow \O_X((m+n)D)
\]
are compatible with the quotients and completions. They therefore induce continuous multiplication maps
\[
 \V_X^m\times \V_X^n\longrightarrow \V_X^{m+n}
\]
and hence topological \(\O_S\)-algebra structures on \(\V_X^0\) and \(\V_X\). The map \(\epsilon_D\) is an \(\O_S\)-algebra homomorphism.
\item 
Since \(D\to S\) is an isomorphism and \(\O_X(-D)|_D\) is the conormal line of
\(D\) in \(X\), the sheaf \(\L=\pi_*\iota^*\O_X(-D)\) is invertible.
It remains to prove that \((\V_X^0,\epsilon_D)\) is Zariski-locally isomorphic to \((\O_S\pow,\epsilon_0)\). Let \(s\in S\). After replacing \(S\) by an affine open neighborhood of \(s\), the conormal line
\[
 \L:=\pi_*\iota^*\O_X(-D)
\]
is generated by a section. Shrinking $S$ if needed, we may choose {an affine open subset $W\subseteq X$ around $\sigma(s)$ and} an equation \(t\) for \(D\cap W\) {in $W$} whose class generates \(\iota^*\O_X(-D)\) {at $\sigma(s)$; replacing $S$ by an affine open neighborhood $U\subseteq S\setminus \pi(D\setminus W)$ of $s$, we have $D|_U\subseteq W$, so $t$ defines a global section of $\wpi\O_X(U)$}. Then \(t\) defines a continuous homomorphism of augmented topological \(\O_S\)-algebras
\[
 \O_S\pow\longrightarrow \V_X^0,
 \qquad z\longmapsto t.
\]
The induced map on associated graded algebras for the \(z\)-adic filtration on
\(\O_S\pow\) and the \(D\)-adic filtration on \(\V_X^0\) is an isomorphism, because \(t^j\) generates the graded piece \(\I_D^j/\I_D^{j+1}\) for every \(j\geq 0\), where \(\I_D=\O_X(-D)\). Since both filtered algebras are complete and separated, and the induced map
on associated graded algebras is an isomorphism, the original homomorphism is
an isomorphism.
\item 
Let \(f:T\to S\) be a morphism, and write
\((X_T,T,\pi_T,D_T)\) for the pullback family. Since every quotient
\(\O_X(nD)/\O_X(kD)\) is {flat over $S$ and} supported on {the finite locally free infinitesimal neighborhood $D^{(n-k)}\hookrightarrow X$ (with $D\simeq S$)}, its formation and pushforward commute with arbitrary base change. Therefore
\[
 f^*\pi_*\bigl(\O_X(nD)/\O_X(kD)\bigr)
 \simeq
 \pi_{T,*}\bigl(\O_{X_T}(nD_T)/\O_{X_T}(kD_T)\bigr).
\]
Passing to the completed inverse limits gives
\[
 \pb f(\V_X^n)
 \simeq
 \widehat{\pi_T}_*\O_{X_T}(nD_T),
\]
compatibly with multiplication and, for \(n=0\), with the augmentations. Taking
\(\varinjlim_n\) gives the corresponding statement for \(\V_X\).
\qedhere
\end{enumerate}
\end{proof}
\begin{example}\label{ex:generic-curve-Tate}
In this example we construct a family of $1$-pointed curves $(X,S,\pi,D)$ such that $\V^0_X=\wpi\O_X$ is not isomorphic to $\O_S\pow$ as topological $\O_S$-algebras. Indeed, let us consider a family of curves $X_0\to S_0$ whose fibers are smooth, geometrically integral and of genus $\neq 1$. {Assuming $S_0\neq\emptyset$,} consider $X:=X_0 \times_{S_0} X_0\to S:= {X_0}$ together with the Cartier divisor $\Delta$ given by the diagonal. Then, the sheaf of $\O_S$-modules
\[
 \I_{\Delta}/\I_{\Delta}^{2}
 \simeq \omega_{X_0/S_0}
\]
is the conormal sheaf of the diagonal. Since it is not the trivial bundle (since the genus is not equal to $1$), the associated power series to $(X, S, \pi, \Delta)$ obtained by \cref{thm:pointed-curve-yields-power-series} is not trivial by \cref{prop:Tate-algebra-splitting-criterion}. 
\end{example}

\begin{example}\label{ex:curve-Tate}
In this example we construct a family of $1$-pointed curves $(X,S,\pi,D)$  such that $\V^0_X=\wpi\O_X$ is not isomorphic to $\O_S\pow$.
Set $S=\mathbb P^1_{\mathbb Z}=\Proj\mathbb Z[\alpha,\beta]$
and $\mathcal L=\mathcal O_S(1)$. On the standard charts $U_0=\Spec\mathbb Z[\lambda]$, $U_\infty=\Spec\mathbb Z[\lambda^{-1}]$, where $ \lambda=\alpha/\beta$,  one has $\alpha=\lambda\beta$ on $U_0$ and
$\beta=\lambda^{-1}\alpha$ on $U_\infty$. Put
\[
\mathcal E=\mathcal O_S\oplus\mathcal L^{-2}\oplus\mathcal L^{-3},
\qquad
\mathbb P=\Proj_S\operatorname{Sym}\mathcal E
\xrightarrow{\pr}S.
\]
The three summands, together with the universal quotient
$\pr^*\mathcal E\to\mathcal O_{\mathbb P}(1)$, provide sections
\begin{gather*}
C\in H^0(\mathbb P,\mathcal O_{\mathbb P}(1)),\\
A\in H^0(\mathbb P,
  \mathcal O_{\mathbb P}(1)\otimes\pr^*\mathcal L^2),\\
B\in H^0(\mathbb P,
  \mathcal O_{\mathbb P}(1)\otimes\pr^*\mathcal L^3).
\end{gather*}
Writing $\widetilde\alpha=\pr^*\alpha$ and
$\widetilde\beta=\pr^*\beta$, define $X=(F)_0$, where
\[
F=B^2C+\widetilde\alpha ABC
 -(\widetilde\alpha^3+\widetilde\beta^3)BC^2-A^3
 +\widetilde\alpha^3\widetilde\beta^3C^3
\]
is a section of
$\mathcal O_{\mathbb P}(3)\otimes\pr^*\mathcal L^6$.
Since $F$ restricts to a nonzero cubic on every fiber, it defines a relative
effective Cartier divisor. Thus $\pi:X\to S$ is proper, flat, and of finite
presentation. Its geometric fibers are integral Weierstrass cubics, and a
discriminant computation shows that, over any field, the generic fiber is
smooth of genus $1$.

Using the quotient convention for $\mathbb P$, define
$\sigma_\alpha:S\to\mathbb P$ by the quotient
\[
q_\alpha=(1,0,\alpha^3):\mathcal E\twoheadrightarrow\mathcal O_S.
\]
It factors through $X$, since substitution into $F$ yields $\alpha^6-(\alpha^3+\beta^3)\alpha^3+\alpha^3\beta^3=0$.  The Jacobian criterion shows that its image lies in $\Xsm$, and we
let $D=\sigma_\alpha(S)$. 
The divisor $D$ is contained in $X'=X\setminus(C)_0$. On $U_0$, put $x_0=A/(\beta^2C)$, $y_0=B/(\beta^3C)$. 
Then $X_0'=X'\times_SU_0$ has equation
\[
y_0^2+\lambda x_0y_0-(\lambda^3+1)y_0-x_0^3+\lambda^3=0,
\qquad
D_0:=D\times_SU_0=(x_0,y_0-\lambda^3)_0,
\]
and the Jacobian criterion gives
\[
\widehat{\mathcal O}_{X_0',D_0}
\simeq\mathbb Z[\lambda][\![f]\!],
\qquad
f=(\lambda^3+1)x_0+\lambda^2(y_0-\lambda^3).
\]
Likewise, on $U_\infty$, with $x_\infty=A/(\alpha^2C)$, $y_\infty=B/(\alpha^3C)$, the equations are
\begin{gather*}
y_\infty^2+x_\infty y_\infty-(1+\lambda^{-3})y_\infty
 -x_\infty^3+\lambda^{-3}=0,\\
D_\infty:=D\times_SU_\infty=(x_\infty,y_\infty-1)_0,
\end{gather*}
and
\[
\widehat{\mathcal O}_{X_\infty',D_\infty}
\simeq\mathbb Z[\lambda^{-1}][\![g]\!],
\qquad g=y_\infty-1.
\]

Over $U_0\cap U_\infty$ one has $x_\infty=\lambda^{-2}x_0$ and
$y_\infty=\lambda^{-3}y_0$. Solving the second affine equation for $x_\infty$
in terms of $g$ then gives
\begin{equation*}
f=\lambda^{-1}g-(\lambda^2+\lambda^{-1})g^2+O(g^3)
\quad\text{in }\mathbb Z[\lambda,\lambda^{-1}][\![g]\!].
\end{equation*}
Hence the invertible $\mathcal O_S$-module attached to the sheaf of power
series is $\mathcal L=\mathcal O_S(1)$. Applying \cref{prop:Tate-algebra-splitting-criterion}, we conclude that $\wpi\O_X$ is not isomorphic to the trivial one as a topological $\mathcal O_S$-algebra. Finally, the same line bundle occurs for every permissible choice of section.
Indeed, the projective-bundle formula and adjunction give
\[
\omega_{\mathbb P/S}\simeq
 \mathcal O_{\mathbb P}(-3)\otimes\pr^*\det\mathcal E,
\qquad \det\mathcal E\simeq\mathcal L^{-5},
\]
and hence $\omega_{X/S}
\simeq\bigl(\omega_{\mathbb P/S}\otimes
 \mathcal O_{\mathbb P}(X)\bigr)\big|_X
\simeq\pi^*\mathcal L$, because $X$ has class
$\mathcal O_{\mathbb P}(3)\otimes\pr^*\mathcal L^6$.
Consequently, for every section $\sigma$ whose image lies in
$\Xsm$,
\[
\mathcal I_\sigma/\mathcal I_\sigma^2
\simeq\sigma^*\omega_{X/S}
\simeq\mathcal L.
\]
Thus no such section has trivial conormal line, and no choice of section makes
the associated sheaf of power series globally trivial.
\end{example}
\begin{corollary}
With the notation of \cref{thm:pointed-curve-yields-power-series}, assume that \(S\) is
affine. {For each $1\leq i\leq r$, let}
\[
 {\L_i:=\I_{D_i}/\I_{D_i}^2}
\]
be the conormal {sheaf} of the section {\(D_i\simeq S\)}. Then there exists a
noncanonical isomorphism of sheaves of power series {in $\PS^{\times r}(S)$,}
\[
 {\prod_{i=1}^r}\bigl(\widehat{\Sym_{\O_S}}{\L_i},\epsilon_0\bigr)
 \xrightarrow{\sim}
 (\wpi \O_X,\epsilon_D),
\]
where \(\epsilon_0\) is the projection to the degree-zero summand.
\end{corollary}

\begin{proof}
Combine \cref{prop:Tate-algebra-splitting-criterion} and \cref{thm:pointed-curve-yields-power-series}.
\end{proof}

\begin{definition}\label{def:rigidified-curve}
A \emph{rigidified $r$-pointed curve} is a tuple
\[
  (X,S,\pi,D,\V^0,\epsilon,\phi),
\]
where:
\begin{enumerate}
  \item \((X,S,\pi,D)\) is a family of $r$-pointed curves;
  \item \((\V^0,\epsilon)\) is a sheaf of power series over \(S\) belonging to $\PS^{\times r}$ (\cref{def:TA});
  \item $\phi:(\V^0,\epsilon)  \xrightarrow{\sim}  (\wpi \O_X,\epsilon_D) $ is an isomorphism of sheaves of power series  over \(S\).
\end{enumerate}
We will also say that \((X,D,\phi)\) is an \((S,\V^0,\epsilon)\)-rigidified curve or that it is a rigidified curve.

An isomorphism between two \((S,\V^0,\epsilon)\)-rigidified curves
\((X',D',\phi')\) and \((X,D,\phi)\) is an \(S\)-isomorphism
\(\alpha:X'\xrightarrow{\sim}X\) carrying \(D'_i\) onto \(D_i\) for all $i$ such that the induced isomorphism
\[
\widehat{\alpha}^{\#}\colon(\wpi\O_X,\epsilon_D) \xrightarrow{\sim}
 (\wpi'\O_{X'},\epsilon_{D'})
\]
is compatible with the two rigidifications \(\phi'\) and \(\phi\), that is, $\widehat{\alpha}^{\#}\circ \phi = \phi'$.
\end{definition}

\begin{remark}
Let \(S=\Spec\Bbbk\), where \(\Bbbk\) is a field. Since every sheaf of power series of rank $1$ over
\(\Spec\Bbbk\) is isomorphic to \((\Bbbk\pow,\epsilon_0)\), a rigidified curve over
\(\Bbbk\) is isomorphic to a triple \((X,(x_1,\ldots ,x_r),\phi)\), where \(X\) is a proper geometrically reduced and geometrically connected curve over \(\Bbbk\), \( (x_1,\ldots ,x_r) \) are pairwise distinct smooth
\(\Bbbk\)-rational points, and
\[
  \phi:\prod^r \Bbbk\pow\xrightarrow{\sim}\widehat\O_{X,x} \qquad x= x_1+\ldots + x_r,
\]
is a continuous isomorphism of augmented topological \(\Bbbk\)-algebras.
\end{remark}

\begin{remark}[Meaning of the rigidification]
In \cref{def:rigidified-curve}, the isomorphism $\phi$  is an isomorphism of sheaves on the Zariski site of \(S\).  Since $\PS$ is a fpqc stack, this condition may be checked after an fpqc covering of \(S\), but the datum itself is a global isomorphism over \(S\), not merely a collection of unrelated local coordinates. This distinction is important.  If one required instead a global isomorphism $  \wpi \O_X\simeq \O_S\pow$, then many families would be excluded: the formal disk attached to a family may be twisted by a nontrivial line bundle (\cref{ex:generic-curve-Tate,ex:curve-Tate}).  The use of sheaves of power series incorporates this descent datum into the definition.
\end{remark}

\begin{corollary}\label{cor:pointed-curve-yields-power-series}
With the notation of \cref{thm:pointed-curve-yields-power-series}, if  $(X,S,\pi,D)$ is a  family of $r$-pointed curves, then
	\[
	\big( X,S,\pi, D,  \V_X^0, \epsilon_D, \Id \big)
	\]
is a rigidified $r$-pointed curve.
\end{corollary}

\begin{proposition}[Pullback]
\label{prop:pullback-rig-curve}
Let $
  (X,S,\pi,D,\V^0,\epsilon,\phi) $ be a rigidified $r$-pointed curve, and let $
  (f,\widetilde f):(S',\V'^0,\epsilon')\to (S,\V^0,\epsilon) $ be a morphism in \(\PS^{\times r}\). Then there is a naturally induced rigidified $r$-pointed curve $
  (X_{S'},S',\pi_{S'},D_{S'},\V'^0,\epsilon',\phi_{S'}), $ called the pullback of \((X,S,\pi,D,\V^0,\epsilon,\phi)\) by
\((f,\widetilde f)\).
\end{proposition}
\begin{proof}
By \cref{prop:pointed-curves-base-change}, $
 (X_{S'},S',\pi_{S'},D_{S'})
 :=(X\times_S S',S',\pi_{S'},D\times_S S') $ is a family of pointed curves. By \cref{thm:pointed-curve-yields-power-series}, formation of
\((\widehat\pi_*\O_X,\epsilon_D)\) commutes with pullback. Hence there is a canonical isomorphism of sheaves of power series $
 \pb f(\widehat\pi_*\O_X,\epsilon_D)
 \xrightarrow{\sim}
 (\widehat{\pi_{S'}}_*\O_{X_{S'}},\epsilon_{D_{S'}}) $. 
We define \(\phi_{S'}\) as the composite
\[
 (\V'^0,\epsilon')
 \xrightarrow[\widetilde f]{{\sim}}
 \pb f(\V^0,\epsilon)
 \xrightarrow{\pb f(\phi)}
 \pb f(\widehat\pi_*\O_X,\epsilon_D)
 \xrightarrow{\sim}
 (\widehat{\pi_{S'}}_*\O_{X_{S'}},\epsilon_{D_{S'}}).
\]
This is an isomorphism of sheaves of power series over \(S'\), so the displayed tuple is a rigidified curve. {Moreover, by functoriality of fiber products and completed pullbacks (\cref{thm:pointed-curve-yields-power-series}(4)), this pullback construction is compatible with the composition of morphisms in $\PS^{\times r}$.}
\end{proof}

\section{Moduli stacks}\label{sec:stacks} 
\subsection{Stack of pointed curves}
\begin{definition}
Let \(\PC_r\) be the category whose objects are families of $r$-pointed curves
\((X,S,\pi,D)\), in the sense of \cref{def:fam-pointed-curves}. A morphism
\[
 (X',S',\pi',D')\longrightarrow (X,S,\pi,D)
\]
consists of a morphism \(f:S'\to S\) together with an isomorphism
\[
 X'\xrightarrow{\sim}X\times_S S'
\]
over \(S'\), carrying \(D'_i\) isomorphically onto \(D_i\times_S S'\) for all $i$. Equivalently, it is a cartesian diagram
\[
\begin{tikzcd}
X'  \arrow[r] \arrow[d,"\pi'"'] &  X \arrow[d,"\pi"] \\
S'  \arrow[r,"f"'] &  S
\end{tikzcd}
\]
whose restriction to the divisors is also cartesian. 

The projection \((X,S,\pi,D)\mapsto S\) makes \(\PC_r\) a category over
\(\Sch\).
\end{definition}
{The following result is} very similar to well-known facts on the stack of curves and, indeed, {follows} formally from the corresponding facts. Nevertheless, we have included {it} for the sake of completeness. 

\begin{proposition}\label{prop:Curves-to-Schfpqc}
The category \(\PC_r\to \Sch_{\mathrm{fpqc}}\) is a stack in groupoids.
\end{proposition}

\begin{proof}
The base change construction of \cref{prop:pointed-curves-base-change}  gives cartesian pullbacks and, thus,  \(\PC_r\) is a category fibered in groupoids. It remains to check effective descent for objects and the sheaf condition for morphisms.

Let \(\{S_i\to S\}_{i\in I}\) be an fpqc cover, and let
\[
 \bigl\{(X_i,S_i,\pi_i,D^i),\alpha_{ij}\bigr\}
\]
be an object of \(\PC_r\) with descent datum. Since each \(\O_{X_i}(D^i)\) is \(\pi_i\)-relatively ample by \cref{prop:curve-alg-space}, effective fpqc descent for schemes endowed with a relatively ample invertible sheaf gives a proper, flat morphism of finite presentation $ \pi:X\to S$
and an effective Cartier divisor \(D\subseteq X\) whose pullback to \(S_i\) is
\(D^i\); see~\cite[Theorem~4.38]{FGA-Explain} for the descent of the scheme and the relatively ample line bundle, and
\cite[\href{https://stacks.math.columbia.edu/tag/03I0}{Lemma 03I0}]{stacks-project}
for effective descent of closed immersions. Applying~\cite[\href{https://stacks.math.columbia.edu/tag/03I0}{Lemma 03I0}]{stacks-project} also to each individual closed immersion $D^i_k \hookrightarrow X_i$ ($1 \le k \le r$) yields pairwise disjoint effective Cartier divisors $D_1, \dots, D_r \subseteq X$ with $D = D_1 + \dots + D_r$ whose pullbacks to $S_i$ are $D^i_1, \dots, D^i_r$. Since being an isomorphism is fpqc local on the target (\cite[\href{https://stacks.math.columbia.edu/tag/02L4}{Lemma 02L4}]{stacks-project}), each composite $D_k \hookrightarrow X \xrightarrow{\pi} S$ is an isomorphism. Geometric reducedness and geometric connectedness of the fibers descend because both properties are fpqc local on the base, and every irreducible component of each geometric fiber $X_{\bar{s}}$ contains some $D_{k,\bar{s}}$, as this holds after lifting $\bar{s}$ to some $S_i$. Finally, the smooth locus commutes with base change ($\Xsm \times_S S_i \simeq X_i^{\mathrm{sm}}$ by~\cite[\href{https://stacks.math.columbia.edu/tag/02V4}{Lemma 02V4}]{stacks-project}); since $D^i \subseteq X_i^{\mathrm{sm}}$ and containment in an open subspace is fpqc local, we obtain $D \subseteq \Xsm$. Thus $(X,S,\pi,D)$ is a family of $r$-pointed curves, and the descent datum is effective.

We now verify descent for morphisms. Let
\((X',S,\pi',D')\) and \((X,S,\pi,D)\) be two objects over the same scheme
\(S\). For every \(S\)-scheme \(T\), set
\[
 \mathcal H(T):=\Hom_T(X'_T,X_T).
\]
The presheaf \(\mathcal H\) is an fpqc sheaf by fpqc descent for morphisms
of schemes (\cite[\href{https://stacks.math.columbia.edu/tag/023Q}{Lemma 023Q}]{stacks-project}). The subpresheaf consisting of morphisms compatible with the divisors is the equalizer of the two natural maps obtained by restricting to \(D'_T\):
\[
 \Hom_T(X'_T,X_T)
 \rightrightarrows
 \Hom_T(D'_T,X_T),
\]
where one map is restriction and the other is the composite
\(D'_T\simeq D_T\hookrightarrow X_T\). Equalizers of sheaves are sheaves. Therefore morphisms in \(\PC_r\) satisfy fpqc descent, and \(\PC_r\) is a stack in groupoids.
\end{proof}

Now,  \cref{thm:pointed-curve-yields-power-series} yields the following result.

\begin{corollary}\label{cor:PC-to-Schfpqc}
Sending $(X,S,\pi,D)$ to $(S, \wpi\O_X , \epsilon_D)$ defines a morphism of stacks in groupoids over $\Schfpqc$
	\[
	\wpi: \PC_r \to \PS^{\times r}.
	\]
\end{corollary}

\subsection{Stack of rigidified curves}
In this subsection we prove that rigidified curves form an fpqc stack. The
point is that the rigidification is best treated as an isomorphism in the
stack of sheaves of power series. This avoids descending truncated formal coordinates
one by one and reduces the proof to two already established facts: the stack
property for pointed curves and the stack property for sheaves of power series.

\begin{definition}\label{def:morphism-rigidified-curves}
Let $(X',S',\pi',D',\V'^0,\epsilon',\phi') $ and $(X,S,\pi,D,\V^0,\epsilon,\phi) $ be rigidified $r$-pointed curves.  A \emph{morphism} from the first one to the second one consists of the following data:
	\begin{enumerate}
		\item a morphism  $ (f,\widetilde f):(S',\V'^0,\epsilon')\to (S,\V^0,\epsilon)$  in \(\PS^{\times r}\);
		\item an isomorphism of \((S',\V'^0,\epsilon')\)-rigidified  $r$-pointed curves
		  \[
			  (X',D',\phi')\xrightarrow{\sim}(X_{S'},D_{S'},\phi_{S'}),
		  \]
		  where the right-hand side is the pullback rigidified curve constructed in
		  \cref{prop:pullback-rig-curve}.
	\end{enumerate}
\end{definition}

\begin{definition}
Let \(\RC\) be the category fibered in groupoids over \(\PS^{\times r}\) whose objects are rigidified curves $(X,S,\pi,D,\V^0,\epsilon,\phi)$ as in \cref{def:rigidified-curve}, and whose morphisms are those of \cref{def:morphism-rigidified-curves}. By composition with \(\PS^{\times r}\to\Schfpqc\), we also regard \(\RC\) as a category fibered in groupoids over \(\Schfpqc\).
\end{definition}
\begin{remark}
All constructions below may be restricted to the open substacks where the geometric fibers have fixed genus $g$ (\cite[\href{https://stacks.math.columbia.edu/tag/0E6H}{Section 0E6H}]{stacks-project}). We shall not include $g$ in the notation, since it plays no role in the stack-theoretic constructions of this section.
\end{remark}

\begin{theorem}\label{thm:wM-is-stack-over-Sch}
\leavevmode
\begin{enumerate}
\item 
There is a canonical isomorphism of fibered categories over $\Sch$
	\[
	\RC 
	\simeq \PC_r\times_{\wpi,\PS^{\times r},\Id} \PS^{\times r}
	\]
where $\wpi$ was defined in  \cref{cor:PC-to-Schfpqc}. In particular, $\RC$ is a stack in groupoids over $\Schfpqc$.
\item 
The forgetful morphism $\RC\to \PC_r$ is an equivalence of stacks in groupoids over $\Schfpqc$. In particular, the relative inertia stack of $\RC\to \PC_r$ is trivial.
\end{enumerate}
\end{theorem}

\begin{proof}\leavevmode
\begin{enumerate}
\item 
The isomorphism  follows from the  description of the \(2\)-fiber products in the category of stacks~\cite[\href{https://stacks.math.columbia.edu/tag/0040}{Lemma 0040}]{stacks-project} and from the description of \(\RC\) as the category of triples (see \cref{def:rigidified-curve})
	\[
		\bigl((X,S,\pi,D),(\V^0,\epsilon),\phi\bigr),
		\quad
		\phi:(\V^0,\epsilon)\xrightarrow{\sim} (\wpi\O_X,\epsilon_D). 
	\]
Now, $\RC$ is a stack since the 2-fiber product on the left hand side of the statement is a stack (\cite[\href{https://stacks.math.columbia.edu/tag/02ZL}{Lemma 02ZL}]{stacks-project}).

\item 
The forgetful morphism is essentially surjective by \cref{cor:pointed-curve-yields-power-series}. Now, let us show that it is fully faithful. Indeed, note that a morphism of rigidified curves from $(X',S',\pi',D',\V'^0,\epsilon',\phi') $ to $(X,S,\pi,D,\V^0,\epsilon,\phi) $ yields a commutative diagram
\[
\begin{tikzcd}
(\wV'^0 , \epsilon' ) \arrow[r,"\sim"',"\phi'"] \arrow[d,"\wr","\widetilde f"']  & 
(   \widehat{\pi'}_{*}\O_{X'}  , \epsilon_{D'} ) \arrow[d,"\wr"] 
\\
(\wV^0_{S'} , \epsilon_{S'} ) \arrow[r,"\sim"', "\phi_{S'}"] & 
(  ( \wpi\O_X)_{S'}^{\widehat{\,}}  , (\epsilon_D)_{S'} ).
\end{tikzcd}
\]
Hence, given two such morphisms inducing the same morphism in $\PC_r$, one obtains two diagrams where top, right and bottom maps coincide. Then, the commutativity implies that the left vertical maps also coincide, and the forgetful functor is faithful. To see that it is full, let $(f, \widetilde{\alpha}) \colon (X', S', \pi', D') \to (X, S, \pi, D)$ be a morphism in $\PC_r$, where $\widetilde{\alpha} \colon X' \xrightarrow{\sim} X_{S'}$ carries $D'_k$ onto $D_{k,S'}$ for all $k$. By \cref{thm:pointed-curve-yields-power-series}(4), $\widetilde{\alpha}$ induces an isomorphism
\[
\widehat{\alpha} \colon (\widehat{\pi}'_*\O_{X'}, \epsilon_{D'}) \xrightarrow{\;\sim\;} (\widehat{\pi}_{S',*}\O_{X_{S'}}, \epsilon_{D_{S'}}) \xrightarrow{\;\sim\;} \pb{f}(\wpi\O_X, \epsilon_D)
\]
in $\PS^{\times r}(S')$. Setting $\widetilde{f} := \pb{f}(\phi)^{-1} \circ \widehat{\alpha} \circ \phi' \colon (\V'^0, \epsilon') \xrightarrow{\sim} \pb{f}(\V^0, \epsilon)$, the pair $(f, \widetilde{f})$ is a morphism in $\PS^{\times r}$ making the above square commute, so $((f, \widetilde{f}), \widetilde{\alpha})$ is a morphism in $\RC$ lifting $(f, \widetilde{\alpha})$.

The triviality of the relative inertia follows from the faithfulness of $\RC\to \PC_r$. \qedhere
\end{enumerate}
\end{proof}
Now, we may endow $\PC_r$ with the inherited fpqc topology of $\Schfpqc$. Further, defining $\O(S):= \Gamma(S,\O_S)$, we obtain a ringed site $(\Schfpqc, \O)$. Thus, we may consider the ringed site $(\PC_r, \O_{\PC_r})$ where we endow $\PC_r$ with the inherited fpqc topology and the sheaf of rings is defined by $\O_{\PC_r}((X,S,\pi, D)):= \Gamma(S,\O_S)$. {We may therefore} consider the topos $\Sh(\PC_r)$ and the category of {quasi-coherent} $\O_{\PC_r}$-modules $\QCoh(\PC_r)$. The same procedure can be applied to $\RC$ and, thus, one has the topos $\Sh(\RC)$ and the category $\QCoh(\RC)$ of {quasi-coherent} $\O_{\RC}$-modules.

\begin{corollary}\label{cor:equivalences-Sh-QCoh}
There are canonical equivalences
\begin{equation}
\begin{gathered}
	\Sh(\PC_r) \simeq \Sh(\RC) 
	\\
	\QCoh(\PC_r) \simeq \QCoh(\RC).
\end{gathered}
\end{equation}
\end{corollary}

\begin{proof}
It follows from  \cref{thm:wM-is-stack-over-Sch}(2),  noting that the forgetful morphism $\RC\to\PC_r$ preserves the structure sheaves ($\O_{\RC}(\X)=\Gamma(S,\O_S)=\O_{\PC_r}(X,S,\pi,D)$) and thus induces a strict equivalence of ringed sites, together with~\cite[\href{https://stacks.math.columbia.edu/tag/06NW}{Lemma 06NW}]{stacks-project} and~\cite[\href{https://stacks.math.columbia.edu/tag/03DM}{Lemma 03DM}]{stacks-project}.
\end{proof}
\begin{corollary}\label{cor:equivalences-RS-deformation}
The stack $\RC$ satisfies {the} Rim--Schlessinger condition {\emph{(RS)}}. Furthermore, {for any field $k$ and any} object ${\X_0=(X_0,\Spec k,\pi_0,D_0,\V_0^0,\epsilon_0,\phi_0)\in \RC(\Spec k)}$, the deformation category of $(\RC, {\X_0})$ is equivalent to the deformation category of $(\PC_r, {(X_0,\Spec k,\pi_0,D_0)})$.
\end{corollary}

\begin{proof}
The stack $\PC_r$ satisfies condition \emph{(RS)} (see~\cite[\href{https://stacks.math.columbia.edu/tag/0E6H}{Section~0E6H}]{stacks-project} and~\cite[\href{https://stacks.math.columbia.edu/tag/06J9}{Section~06J9}]{stacks-project}). Note that the Rim--Schlessinger condition and deformation categories are invariant under equivalence of stacks. Thus, the result follows from \cref{thm:wM-is-stack-over-Sch}(2).
\end{proof}

Once we now that the stacks $\RC$ and $\PC_r$ are equivalent, we aim at describing $\PC_r$ as a ``double quotient'' of $\RC$. This goal will be attained in \cref{thm:doublequotient}.

Observe that, mapping $(X,S,\pi,D,\V^0,\epsilon,\phi)$ to $((X,S,\pi,D),(\V^0,\epsilon))$ defines a morphism of stacks
	\[
	\RC \simeq 
	\PC_r\times_{\wpi,\PS^{\times r},\Id} \PS^{\times r}
	\to 
	\PC_r\times_{\Schfpqc} \PS^{\times r}.
	\]
Let $\I_{\pr_1}$ be the relative inertia stack of $\pr_1: \PC_r\times_{\Schfpqc} \PS^{\times r} \to \PC_r$. We endow $\PC_r\times_{\Schfpqc} \PS^{\times r}$ with the topology inherited from $\Schfpqc$. Define a functor, for $T\to \PC_r\times_{\Schfpqc} \PS^{\times r}$ associated to $(X,S,\pi,D,\V^0,\epsilon)$
	\begin{equation*}
	\cG ( T) :=  T\times_{\PC_r\times_{\Schfpqc} \PS^{\times r}} \I_{\pr_1} 
	\end{equation*}
which is canonically isomorphic to $\Aut_{\PS^{\times r}(T)} (\V^0,\epsilon)$. Then, $\cG$ is a sheaf of groups over $\PC_r\times_{\Schfpqc} \PS^{\times r}$ since $\I_{\pr_1}$  is a stack (\cite[\href{https://stacks.math.columbia.edu/tag/050P}{Section 050P}]{stacks-project}).

\begin{theorem}\label{thm:wM-bitorsor}
It holds that  $\RC   \to \PC_r \times_{\Schfpqc} \PS^{\times r}$ is canonically a $\cG$-torsor where the action is given by 
	\begin{equation}\label{eq:wM-bitorsor}
	\psi \cdot ( X,S,\pi, D, \V^0,\epsilon, \phi)  :=
	( X,S,\pi, D, \V^0,\epsilon, \phi \circ \psi^{-1}).
	\end{equation}
In particular, there is an equivalence of stacks over $\Schfpqc$
	\begin{equation*}
	  [ \RC  / \cG ] \simeq \PC_r \times_{\Schfpqc} \PS^{\times r}.
	\end{equation*}
\end{theorem}

\begin{proof}
Over the object $((X,S,\pi,D),(\V^0,\epsilon))$ of $\PC_r \times_{\Schfpqc} \PS^{\times r}$,  $\cG$ is the automorphism group of $(\V^0,\epsilon)$. Recalling \cref{thm:TA-torsors} and noting that the fiber of $\RC\to \PC_r \times_{\Schfpqc} \PS^{\times r}$ over $((X,S,\pi,D),(\V^0,\epsilon))$ is  $\Isom( (\V^0,\epsilon) , (\wpi \O_X, \epsilon_D))$, the first claim follows and, thus, \eqref{eq:wM-bitorsor} also holds.
\end{proof}

We now recall the standard facts on rigidification by the full inertia (\cite[\href{https://stacks.math.columbia.edu/tag/036X}{Section 036X}]{stacks-project}, \cite{AbramovichOlssonVistoli},  \cite[IV.2.3.18]{Giraud}). This also fixes the notation used below for the subgroup of automorphisms that is to be killed, and for the universal property of the resulting quotient stack.

\begin{definition}
Let $\mathcal S$ be a site, and let $\X$ be a stack in groupoids over
$\mathcal S$ with inertia stack $\I_{\X}$. Let $ H\subseteq \I_{\X}$ be a normal subgroup object. Thus, for every
object $U\in \mathcal S$ and every object $x\in \X(U)$, we are given a
normal subsheaf of groups $ H_x\subseteq \underline{\Aut}_U(x)$ on the slice site $\mathcal S/U$, compatibly with pullback and
conjugation.

Define a prestack $(\X\fslash H)^{\mathrm{pre}}$ over $\mathcal S$ as
follows. Its objects over $U\in \mathcal S$ are the objects of $\X(U)$.
If $x\in \X(U)$, $y\in \X(V)$, and $u:U\to V$ is a morphism in
$\mathcal S$, then the sheaf of morphisms from $x$ to $y$ over $u$ is
\[
 \underline{\Hom}_{(\X\fslash H)^{\mathrm{pre}}}
  (x,u^*y)
 :=
 \underline{\Hom}_{\X}(x,u^*y)/H_x,
\]
where $H_x$ acts by precomposition. Equivalently, one may quotient by
$H_{u^*y}$ acting by postcomposition.

The rigidification of $\X$ by $H$, denoted by $\X\fslash H$,   is defined as the stackification of   $(\X\fslash H)^{\mathrm{pre}}$. The natural functor
\[
 \X\longrightarrow (\X\fslash H)^{\mathrm{pre}}
\]
followed by stackification gives a morphism
\[
 \rho:\X\longrightarrow \X\fslash H.
\]
\end{definition}
The pair $(\X\fslash H,\rho)$ has the following universal property. Let
${\mathcal Z}$ be a stack in groupoids over $\mathcal S$. Precomposition with
$\rho$ induces an equivalence between the groupoid of morphisms $\X\fslash H\to  {\mathcal Z}$ and the full subgroupoid of morphisms $ F:\X\to  {\mathcal Z} $ such that, for every object $U\in\mathcal S$, every object
$x\in \X(U)$, and every local section $ h\in H_x(W)$ over an object $W\to U$ of $\mathcal S/U$, one has $ F(h)=\operatorname{id}_{F(x)|_W}$. Equivalently, for every $x\in \X(U)$, the subsheaf $H_x$ is contained
in the kernel of the morphism of automorphism sheaves $\underline{\Aut}_U(x)
 \to
 \underline{\Aut}_U(F(x))$.
  
In particular, let
\[
 F:\X\longrightarrow {\mathcal Y}
\]
be a morphism of stacks over $\mathcal S$, and let $ \I_{\X/{\mathcal Y}}:=\ker\bigl(\I_{\X}\to F^*\I_{\mathcal Y}\bigr)$ be the relative inertia (\cite[\href{https://stacks.math.columbia.edu/tag/036X}{Section 036X}]{stacks-project}). Since every element of $I_{\X/{\mathcal Y}}$ is sent by
$F$ to the identity automorphism, the morphism $F$ factors canonically,
up to a unique $2$-isomorphism, through the rigidification by the
relative inertia:
\[
\begin{tikzcd}
\X \arrow[rr,"F"] \arrow[rd,"\rho"'] & & {\mathcal Y} \\
& \X\fslash I_{\X/{\mathcal Y}} \arrow[ru,"\overline F"'] &
\end{tikzcd}
\]

\begin{theorem}\label{thm:doublequotient}
Let \(\I_{[\RC/\cG] / \PC_r} \) be the relative inertia of the morphism $p: [\RC/\cG]
 \to\PC_r$. Then, there are equivalences of stacks in groupoids over $\Schfpqc$:
 \begin{equation*} 
	\I_{[\RC/\cG] / \PC_r}  \simeq [\RC/\cG] \times_{\PS^{\times r}} \I_{\PS^{\times r}} 
\end{equation*}
and
\begin{equation*}
	[ \RC  / \cG  ] \fslash \I_{[\RC/\cG] / \PC_r} \simeq \PC_r.
	\end{equation*}
\end{theorem}

\begin{proof} 
Let $\X:= [\RC/\cG]$ and note that  $\X  \to  \PC_r$ is  a gerbe (it is the base change of $\PS^{\times r}$ by $\PC_r\to\Schfpqc$). By the intrinsic characterization of gerbes,
for any two objects \(x,x'\in\X(S)\), the natural morphism of sheaves
\[
\Isom_{\X}(x,x')
\longrightarrow
\Isom_{\PC_r}(p(x),p(x'))
\]
is locally surjective, and for \(x=x'\) its kernel is exactly \(\I_x\); see
\cite[\href{https://stacks.math.columbia.edu/tag/06P1}{Lemma 06P1}]{stacks-project}. Hence the stack obtained by rigidifying the
gerbe \(\X\to\PC_r\) by its full relative inertia $\I$ is
canonically equivalent to \(\PC_r\):
\[
\X\fslash \I \simeq \PC_r.
\]
Indeed,  it is locally essentially surjective because \(p\) is a
gerbe, and it is fully faithful because the quotient by \( \I  \) identifies exactly
the automorphisms acting trivially on \(\PC_r\). See also~\cite[Chap.~IV]{Giraud} and~\cite[Appendix~A]{AbramovichOlssonVistoli}.
\end{proof}
\begin{remark}
 It is worth pointing out the parallelism with the case of vector bundles since it is well known that the moduli stack of vector bundles can be described as a double quotient (e.g.~\cite{Beauville-Laszlo-conformal, faltings, knr}). {Just as} vector bundles can be recovered by gluing trivial ones (see, for instance, \cite{BelkaleFakhruddin-Triviality}), objects of the stack $\RC$ can be obtained by gluing ``trivial'' objects (see \cref{prop:Tate-algebra-P1Z} and \cref{thm:wM-bitorsor,thm:doublequotient}).
\end{remark}


\section{Applications and future work}\label{sec:application-future}
The purpose of this section is to recover known local constructions,
not to give new proofs of them. In both applications, our contribution is the
coordinate-free formulation, compatibility with base change, fpqc descent, and
transport of the resulting objects to the stacks $\RC$ and $\PC_r$.

We illustrate this over arbitrary bases in $\Schfpqc$ via relative Contou--Carr\`ere symbols and reciprocity laws, and over $\Schfpqc[\bbC]$ via affine Kac--Moody algebras and sheaves of coinvariants on $(\RC,\O_{\RC})$ and $(\PC_r,\O_{\PC_r})$.

\subsection{Arithmetic application: A characterization of the residue}\label{sec:arithmetic-CC}

In this section we show how sheaves of power series provide a natural characterization of the residue (\cref{thm:TrRes}). In a future work, we will give the details and applications of this approach. Now, we begin with some facts in the affine setup. 

Let $A$ be a ring,  and consider the Tate algebras $V^0:= A\pow$ and $V:=A\Lau$. Consider the $A$-module of differentials $\Omega_{V^0/A}$  and the derivation $\dd: V^0 \to \Omega_{V^0/A}$ (and similarly for $V$). We define the $A$-module of continuous differentials $\Omega^{c}_{V^0/A}$ as the quotient of $\Omega_{V^0/A}$ by the submodule generated by $\{\dd f - f' \dd z \vert f\in V^0\}$ and, abusing of notation, we also denote by $\dd$ the composition of $\dd$ with the quotient map. Then, the map $f\dd g\mapsto f g' \dd z$ induces a canonical $V^0$-linear isomorphism $\Omega^{c}_{V^0/A} \simeq V^0 \dd z$ which is continuous. Note that all these definitions also hold for $V$ instead of $V^0$. 

Now, let $\res : \Omega^{c}_{V/A} \to A$ be the continuous $A$-linear map defined by $\Res(\sum_{i\gg \infty} a_i z^i \dd z)= a_{-1}$ where $A$ has the discrete topology.  Recall that it induces a continuous isomorphism of $A$-modules
	\[
	\Omega^{c}_{V/A} \xrightarrow{\sim} \Hom_{A}^c(V, A) 
	\qquad
	\omega\mapsto \big( f \mapsto \Res f\omega\big),
	\]
where the superscript $c$ denotes continuous morphisms. For a previous approach to the residue in terms of continuity, see~\cite{GorchinskiyOsipov}.

\begin{proposition}
\label{prop:A-valued-classification}
Let $A$ be an arbitrary ring and let $\rho:\Omega^c_{V/A}\to A$ be continuous and $A$-linear. It holds:
\begin{enumerate}
\item There is a unique $h\in V$ such that
\begin{equation}\label{eq:rho=aRes}
\rho(f\dd z)=\Res(h f\dd z).
\end{equation}
For this $h$, $\rho\circ\dd=0$ if and only if $\dd h =0$.
\item  $\rho$ is invariant under $\Aut^c_{\text{$A$-alg}} V$ if and only if $h \in A$ (i.e. $\rho=h\Res$ for some  $h\in A$).
\end{enumerate}
\end{proposition}

\begin{proof}
Continuity gives $N$ such that $\rho(z^N A\pow\dd z)=0$. For $h_n:= \rho(z^{-1-n} \dd z)$, observe that $h_n=0$ for $n< -N$ and set  $h := \sum_n h_n z^n \in A\Lau$.  Since $ \rho(z^m\,\dd z)=h_{-1-m}$, continuity and linearity yields $\rho(f \dd z)=\Res(h f \dd z)$. 

For $f=\sum_nf_nz^n$, one obtains $\rho(\dd f)=\Res(hf' \dd z)=\sum_{n\ne0}n f_nh_{-n}$ and, thus, $\rho\circ \dd=0$ if and only if $\dd h=0$. 

Suppose $\rho$ is invariant under every continuous $A$-algebra automorphism of $V$. On the one hand, $\rho$ is invariant under 
$\sigma_\ell(z)=z(1+z^\ell)$, for all $\ell>0$ and, thus
\[
\Res(hf\,\dd z)=\Res(h\,\sigma_\ell^*(f\,\dd z)).
\]
On the other hand, the residue is also invariant, i.e. 
\[ 
\Res(h\,\sigma_\ell^*(f \dd z)) =\Res(\sigma_\ell^{-1}(h)f \dd z).
\] 
Uniqueness of the $h$ therefore yields $\sigma_\ell(h)=h$ for all $\ell>0$. By~\cite{Levashev-arXiv:2609.06010v1}, $h\in A$, and consequently $\rho=h \Res$.

Conversely, if  $\rho=h\Res$, then  $\rho$ is invariant  since it is given by~\eqref{eq:rho=aRes}. And, indeed, $h := \rho(z^{-1} \dd z)$.
\end{proof}

Note that all the above constructions are functorial with respect  to ring homomorphisms $A\to A'$ and that, moreover, they are equivariant with respect to the action of continuous $A$-algebra automorphisms of $V$. 

Furthermore, if $R$ is a ring such that $A$ is an $R$-algebra, the constructions commute with base change $R\to R'$ (taking completed tensor products) and equivariant with respect to the action $R$-algebra automorphisms of $A$.

From now on, let  $R$ be a ring such that $A$ is an $R$-algebra which is finite locally free as $R$-module (of positive rank everywhere).

\begin{proposition}
\label{prop:R-valued-classification}%
Let $R\to A$ be finite \`etale (of positive rank everywhere). Let $\widetilde\rho:\Omega^c_{V/A}\to R$ be $R$-linear, continuous and invariant under $\Aut^c_{\text{$A$-alg}} V$.  

If $\widetilde\rho$ is invariant under the group functor $\underline{\Aut}_{\text{$R$-alg}}A$ (i.e. for all $R\to R'$, the map $\widetilde\rho_{R'}$ is invariant under the group  ${\Aut}_{\text{$R'$-alg}}A_{R'}$), then  there is a unique $r\in R$ such that 
\[
\widetilde\rho =r \Tr_{A/R} \circ \Res.
\] 
\end{proposition}

\begin{proof}
The same argument as in the proof of \cref{prop:A-valued-classification},  but with coefficients in $\Hom_R(A,R)$, produces a unique $T:A\to R$ such that
	\[
	\widetilde\rho=T\circ\Res,  \qquad T(a)=\widetilde\rho(a z^{-1}\dd z).
	\]

For an $R$-algebran $R'$ and an $R'$-algebra automorphism $\psi$ of $A_{R'}$, since $\psi$ acts on $\omega$ of $\Omega^c_{\widehat{V}_{R'}/A_{R'}}$  coefficientwise, it holds that 
\[
\Res_{R'}(\psi_*\omega)=\psi(\Res_{R'}\omega).
\]
Applying $T_{R'}:=T\otimes\Id_{R'}$ and recalling that $\widetilde\rho_{R'}$ is invariant, we have $(T_{R'}\circ\psi-T_{R'})\circ\Res_{R'}=0$ which implies
\[
T_{R'}\circ\psi=T_{R'},
\]
by the surjectivity of $\Res$. Thus, $T_{R'}$ is invariant under the action  ${\Aut}_{\text{$R'$-alg}}A_{R'}$.

On each closed and open component of constant rank $n>0$, choose a faithfully flat finite-étale cover $R'$ with $A_{R'}\simeq\prod_{i=1}^nR'e_i$. After passing to a finite étale splitting cover, the trace map
is given by the sum of the coordinate projections, hence the trace map is surjective and this property descend by faithful flatness. Since the rank is positive, we may choose $a\in A$ with $\Tr(a)=1$.

Write $r_i=T_{R'}(e_i)$. Transposition invariance gives $r_1=\cdots=r_n=:r'$. Since the split trace is summation, $T_{R'}=r'\Tr_{A_{R'}/R'}$. Evaluation at $a$, with $\Tr(a)=1$, then gives $r'=T(a)\otimes1$. Because $n>0$, the representing scalar $r'$ is unique. Its two pullbacks to $R'\otimes_R R'$ therefore agree. The faithfully flat equalizer descends it to $r\in R$, and descending the functional identity gives
\[
T=r\Tr_{A/R}.
\]
Consequently, $\widetilde\rho=r\Tr_{A/R}\circ\Res$. Finally, since $\Tr(a)=1$, evaluation at $a z^{-1}\dd z$ gives $r=T(a)$. Thus the representing scalar is unique.
\end{proof}

Now, we transport all these facts to the stack of sheaves of power series. Fix a scheme $S$ in $\Schfpqc$. Consider the corresponding localization site, $\Schfpqc[S]$, and consider the stack (\cref{prop:PSn-stack})
\[
	\PS_S := \PS \times_{\Schfpqc} \Schfpqc[S]
	\]
over the site $\Schfpqc[S]$. In the following, we endow $\PS_S$ with the inherited topology of $\Schfpqc[S]$. Recall that $\Schfpqc$ is a ringed site and, thus, $\PS_S$ inherits also the structure of ringed site by setting $\O_{\PS}(\V^0, \cA,\epsilon) := \Gamma(T, \O_T)$ for $(\V^0, \cA,\epsilon)$ in $\PS_S(T)$.  Let $\widetilde\cA$ be be the sheaf of $\O_{\PS}$-modules on $\PS_S$ defined by  $\widetilde\cA(\V^0, \cA,\epsilon) := \Gamma(T, \cA)$. 

Let $\widetilde\V$ be the functor of $\widetilde\cA$-modules defined by
$\widetilde\V(\V^0,\cA,\epsilon):=\Gamma(T,\wV_T)$. Following
\cref{sec:Tate-sheaves}, consider the natural filtration
$(\wV^n)_{n\in\Z}$ of the Tate sheaf $\wV$ on $T$; it is intrinsic to
the Tate-algebra structure, hence preserved by changes of augmented
formal coordinates. For each $n$, the quotient $\wV/\wV^n$ is locally a
direct sum of copies of $\cA$ (the truncation complement of $\wV^n$),
so it is quasi-coherent whenever $\cA$ is, and its formation commutes
with arbitrary base change because direct sums commute with tensor
products. By \cite[\href{https://stacks.math.columbia.edu/tag/03DT}{Lemma 03DT}]{stacks-project}, the functor
$\xi\mapsto\Gamma(T,\wV/\wV^n)$ on $\PS_S$ is therefore an fpqc sheaf.
Finally, completeness of $\wV$ gives $\wV=\varprojlim_n\wV/\wV^n$;
global sections commute with this inverse limit, so
$\widetilde\V=\varprojlim_n\bigl(\xi\mapsto\Gamma(T,\wV/\wV^n)\bigr)$,
and small limits of sheaves on a site are computed objectwise, hence
are sheaves. Therefore $\widetilde\V$ is an fpqc sheaf on $\PS_S$.

Having in mind the equivariant properties of the module of differentials, the local structure of a sheaf of power series~\eqref{eq:TA-locallytrivial} and that $\PS_S$ is a stack over $\Schfpqc$, an analogous argument as above shows that 
	\[
	\widetilde\Omega^c (\V^0, \cA,\epsilon) := \Gamma(T, \Omega^{c}_{\V/\cA}),
	\]
defines a fpqc sheaf on $\PS_S$ (where $(\V^0, \cA,\epsilon)$ in $\PS_S(T)$, $T$ is a $S$-scheme and $\V$ as defined in \cref{rem:VattachedtoV0Aepsilon}).  

Note that the topology of $\wV_T$ endows  $\widetilde\Omega^c$ and $\widetilde\V$ with the structure of topological $\O_{\PS}$-modules. We endow $\O_{\PS}$ and $\widetilde\cA$ with the discrete topology.

Then, $\dd$, $\Res$ (see \cref{prop:A-valued-classification}) and the trace yield continuous maps of   $\O_{\PS}$-modules
\[
\dd : \widetilde\V \to \widetilde\Omega^c 
\qquad 
\Res : \widetilde\Omega^c\to  \widetilde\cA
\qquad
\Tr : \widetilde\cA \to \O_{\PS}.
\]

Since finite \`etale is fpqc local in the base (\cite[\href{https://stacks.math.columbia.edu/tag/02YJ}{Section 02YJ}]{stacks-project}), it makes sense to consider the substack $\iota: \PS_S^{\text{f.\`et.}}\to \PS_S$ consisting of triples $(\V^0,\cA,\epsilon)$ over $T$ such that $\O_T\to \cA$ is finite \`etale, where this means that for every open affine subscheme $U$ of $T$, the morphism $\O_T(U)\to \cA(U)$ is  finite \`etale. We also say that $\iota^*\O\to \iota^*\widetilde\cA$ is  finite \`etale. Observe that $\PS_S^{\times r} := \PS^{\times r} \times_{\Schfpqc} \Schfpqc[S]$ is a substack of $\PS_S^{\text{f.\`et.}}$ for all $r\geq 1$.

The next result is a characterization (existence and uniqueness) of the residue over curves. 

\begin{theorem}
\label{thm:TrRes}%
Consider the fpqc sheaves $\iota^* \widetilde\Omega^c$ and $\iota^* \widetilde\V$ on the stack $\PS_S^{\text{f.\`et.}}$. 

The sheaf of $\iota^* \O_{\PS}$-modules consisting of continuous morphisms $\rho: \iota^* \widetilde\Omega^c \to \iota^* \O_{\PS}$ is the invertible sheaf generated by $\Tr\circ\Res$. 
\end{theorem}

\begin{proof}
It suffices to observe that morphisms in $\PS$ (\cref{def:TA}) consist of those coming from base change $ S'\to S$, automorphisms of $\cA$ as an $\O_S$-algebra and automorphisms of $\V^0$ as a topological $\cA$-algebras. Then \cref{prop:R-valued-classification} implies the result.
\end{proof}

We now interpret the consequences of this result in terms of families of curves. Let $T$ be a $S$-scheme and $\X= (X,T,\pi,D)$ be a family of $r$-pointed curves as in \cref{def:fam-pointed-curves}.  \cref{thm:pointed-curve-yields-power-series} implies that  $(\wpi\O_X,\pi_*\O_D,\epsilon_D)\in\PS^{\times r}(T)$ and let $\V_{\X}$ be the sheaf of Tate algebras defined there. Recalling the functor $\wpi: \PC_r \to \PS^{\times r}$, we obtain the sheaf 
	\[
	(\wpi)^*  \widetilde\V \qquad\text{on } 
	\PC_r \times_{\wpi,\PS^{\times r},\Id}\PS_S^{\times r},
	\]
and, explicitly
	\[
	\big( (\wpi)^*  \widetilde\V \big)  (X,T,\pi,D) := 
	\Gamma(T, \V_{\X}).
	\]

It is well known that for a pointed curve over a field $X\to \Spec\k$, an effective Cartier divisor $D=x_1+\ldots + x_r$ where $x_i$ are smooth, it holds that 
	\begin{equation}\label{eq:Residue}
	\sum_{x_i\in \vert D\vert } \Res_{x_i} f \dd g =0 \qquad \forall f, g \in H^0(X\setminus D,\O_X).
	\end{equation}
This property is now globalized as follows. 

\begin{corollary}\label{cor:thm-residues}
The composite
	\[
	 (\wpi)^*  \widetilde\V \otimes (\wpi)^*  \widetilde\V 
	 \xrightarrow{ \Id\otimes\dd } 
	  (\wpi)^* \widetilde\Omega^c
	  \xrightarrow{ \Tr \circ \Res } 
	  \O_{\PC}
	\]
is zero when restricted to the locus of $\PC$ consisting of smooth curves. 
\end{corollary}

\begin{proof}
Since $\iota^* \widetilde\V$ and $\iota^* \widetilde\Omega^c$ are fpqc sheaves (as established in \cref{sec:arithmetic-CC}) and the statement is fpqc local in $S$, we may assume that $\widetilde\V = \O_S\Lau$. Then, in order to verify the statement is suffices to check it at every object of $\PC$ over a $S$-scheme $T$ such that the fibers over the geometric points of $T$ are smooth curves (\cite[\href{https://stacks.math.columbia.edu/tag/03OJ}{Theorem 03OJ}]{stacks-project}). Further, by Nakayama, we may restrict to the case $T=\Spec \k$. Then, \eqref{eq:Residue} yields the result. 
\end{proof}

\subsection{Kac--Moody sheaves on the curve stacks}\label{sec:KM-coinvariants}

We now explain how the power-series and pointed-curve formalism can be used in representation theory. Tsuchiya--Ueno--Yamada construct sheaves of vacua on local universal families
of stable pointed curves with formal neighbourhoods, using integrable
highest-weight modules and quotients by currents regular away from the
markings~\cite{TUY}.  In that setting they also establish
coherence, local freeness, projectively flat connections, and factorization.
Beilinson--Drinfeld and Frenkel--Ben-Zvi formulate coordinate-free chiral- and
vertex-algebraic versions of these constructions
\cite{Beilinson-Drinfeld,frenkel_benzvi}; Mukhopadhyay supplies the required
conformal-weight correction and torsor twist~\cite{Mukhopadhyay}.
We package these
constructions on $\PS_r$, $\PS^{\times r}$, and $\RC$: the intrinsic residue
pairing and power-series torsor give compatibility with base change and
descent to $\PC_r$.

Throughout this subsection we work over $\Schfpqc[\bbC]$ and fix $r\geq1$, a finite-dimensional simple Lie algebra
$\fg$ with Cartan subalgebra $\mathfrak h$, a nondegenerate invariant
symmetric form on $\fg$, $\ell\in\Z_{\geq0}$, and dominant integral weights
$\vec\lambda=(\lambda_1,\dots,\lambda_r)$ of level $\ell$.  Normalize the
induced form on $\mathfrak h^*$ by $\langle\theta,\theta\rangle=2$ for the
longest root $\theta$.

Take $r\geq 1$. Fix a finite-dimensional simple Lie algebra $\fg$ over $\bbC$. Choose a Cartan subalgebra $\mathfrak h$ of $\fg$, and fix a nondegenerate $\fg$-invariant symmetric bilinear form on $\fg$. We use the induced form on $\mathfrak h^*$ for weights and roots, normalized by $\langle\theta,\theta\rangle=2$ for the longest root $\theta$. A level $\ell\geq 0$ and a tuple $\vec\lambda=(\lambda_1,\dots,\lambda_r)$ of dominant integral weights of that level are also fixed. Because arithmetic genus is locally constant in our flat proper families, every construction below can be restricted to a fixed-genus open and closed piece of $\PC_r$.

Take $(\V^0,\cA,\epsilon)\in\PS_r(S)$ and write $\V=\varinjlim_n\V^n$. The
\emph{affine Kac--Moody algebra} (without derivation) has the underlying module
and bracket
\begin{gather*}
\widehat{\fg}(\V^0,\cA,\epsilon)
 :=(\fg\otimes_{\bbC}\V)\oplus\mathbf c\O_S,
 \qquad[\mathbf c,-]=0,\\
[X_1\otimes v_1,X_2\otimes v_2]
 =[X_1,X_2]\otimes v_1v_2+
 \langle X_1,X_2\rangle R(v_1,v_2)\,\mathbf c .
\end{gather*}
The skew-symmetric $2$-cocycle $R$ makes this a central extension, compatible
with completed pullback on $\PS_r$ (\cref{sec:arithmetic-CC}).

Now let $\X=(X,S,\pi,D,\V^0,\epsilon,\phi)\in\RC(S)$, so that
$\cA=\prod_{i=1}^r\O_S$, and put
$\widehat{\fg}(\X):=\widehat{\fg}(\V^0,\cA,\epsilon)$.  Via $\phi$, relative
meromorphic functions away from $D$ define the out-algebra
\begin{equation}\label{eq:out-algebra}
\widehat{\fg}_{\mathrm{out}}(\X)
 :=\operatorname{Im}\Bigl(\fg\otimes_{\bbC}
 \Bigl(\varinjlim_{n\in\Z}\pi_*\O_X(nD)\Bigr)
 \longrightarrow\fg\otimes_{\bbC}\V_X
 \xrightarrow{\phi^{-1}}\fg\otimes_{\bbC}\V\Bigr).
\end{equation}
The Theorem of the Residues kills the central term on this image, so
$\widehat{\fg}_{\mathrm{out}}(\X)$ is a Lie subalgebra of
$\widehat{\fg}(\X)$ (\cref{cor:thm-residues}).
 This is the algebraic operation that will later be killed to obtain coinvariants.

Let $H_{\lambda_i}$ be the irreducible integrable highest-weight module of
level $\ell$ \cite[Proposition~1.1.2]{TUY}, and set
$H_{\vec\lambda}:=\bigotimes_{i=1}^rH_{\lambda_i}$.  With $\rho$ the half-sum
of positive roots, $h^\vee$ the dual Coxeter number, and
$H_\lambda=\bigoplus_{d\ge0}H_\lambda(d)$ the energy decomposition, define the
Sugawara anomaly and the conformal-weight correction by
\begin{gather*}
\Delta_\lambda=\frac{\langle\lambda,\lambda+2\rho\rangle}{2(\ell+h^\vee)},
\qquad L_0v=(\Delta_\lambda+d)v\quad(v\in H_\lambda(d)),
 \\
\widetilde H_\lambda:=H_\lambda\otimes_{\bbC}\bbC\,\mathrm \dd z^{\Delta_\lambda},
\qquad
\widetilde H_{\vec\lambda}:=\bigotimes_{i=1}^r\widetilde H_{\lambda_i}.
\end{gather*}
Local nilpotency and loop equivariance are standard
\cite[\S\S1.2--1.4]{TUY}; after the twist the scaling weights are integral, so
Mukhopadhyay's criterion gives the algebraic $\prod_{i=1}^r\Aut\D$-action
\cite[Proposition~5.2 and~\S5.2]{Mukhopadhyay}.

Let $P_{(\V^0,\epsilon)}$ denote the right $(\prod_i\Aut\D)$-torsor attached to $(\V^0,\epsilon)$ by \cref{thm:TA-torsors}. The construction of \cref{thm:C} now places this torsor at the center of the application: define the associated module
\begin{equation}\label{eq:associated-highest-weight}
\cH_{\vec\lambda}(\X)
 :=P_{(\V^0,\epsilon)}
 \times^{\prod_{i=1}^r\Aut\D}
 \bigl(\widetilde H_{\vec\lambda}\otimes_{\bbC}\O_S\bigr).
\end{equation}
It is quasi-coherent because the torsor is Zariski-locally trivial. Local trivializations recover the ordinary highest-weight modules up to conformal-weight convention. The equivariance under coordinate changes identifies the loop actions on overlaps, giving a canonical action of $\widehat{\fg}(\X)$ by the usual comparison in the associated-bundle construction~\cite[\S5.3]{Mukhopadhyay}.

The remaining step is purely algebraic: take the quotient by the out-algebra.

\begin{definition}
With the notation above, the \emph{sheaf of coinvariants} associated with $\X$ and $\vec\lambda$ is
\[
\W_{\vec\lambda}(\X)
 :=\cH_{\vec\lambda}(\X)\big/\widehat{\fg}_{\mathrm{out}}(\X)\cH_{\vec\lambda}(\X).
\]
\end{definition}

This is the coordinate-free sheaf version of TUY's Definition 4.1.2 and of the vertex-algebraic sheaf of coinvariants in~\cite[\S8.2.7]{frenkel_benzvi}. Our specific moduli datum is the power-series torsor together with its place in the gerbe description of $\PC_r$.

\begin{theorem}
The assignments $\X\mapsto\widehat{\fg}(\X)$ and $\X\mapsto\W_{\vec\lambda}(\X)$ form, compatibly with all pullbacks in $\RC$, a sheaf of Lie $\O_{\RC}$-algebras and an $\O_{\RC}$-module. They consequently descend canonically to $\PC_r$ via \cref{cor:equivalences-Sh-QCoh}.
\end{theorem}

\begin{proof}
Power-series completion, residue pairing, the associated torsor, and the corrected coordinate representation all commute with base change on $S$. For the out-algebra, \cref{thm:pointed-curve-yields-power-series}(4) and cohomology and base change give finite locally freeness of $\pi_*\O_X(nD)$ for $n\gg0$: since $\O_X(D)$ is $\pi$-ample, one has, after Noetherian approximation and Zariski localization, $H^q(X_s,\O_{X_s}(nD_s))=0$ for all $q\geq1$ and every $T\to S$. Passing to the colimit in~\eqref{eq:out-algebra} therefore gives
\[
f^*\Bigl(\varinjlim_{n\in\Z}\pi_*\O_X(nD)\Bigr)
 \xrightarrow{\sim}\varinjlim_{n\in\Z}\pi_{S',*}\O_{X_{S'}}(nD_{S'}).
\]
The latter map is compatible with the Lie and module actions. Taking the quotient forming $\W_{\vec\lambda}$ is right exact, so it gives cocycle-compatible isomorphisms $f^*\W_{\vec\lambda}(\X)\simeq\W_{\vec\lambda}(\X_{S'})$. These isomorphisms specify the required sheaves on $\RC$, and the equivalence in \cref{cor:equivalences-Sh-QCoh} transports them to $\PC_r$.
\end{proof}

\begin{theorem}
$\W_{\vec\lambda}\in\QCoh(\RC)$, and consequently it defines a quasicoherent sheaf on  $\QCoh(\PC_r)$.
\end{theorem}

\begin{proof}
Choose an affine open cover $U_i$ of $S$ trivializing $P_{(\V^0,\epsilon)}$ (\cref{thm:TA-torsors,lem:AutD-torsors-zariski-local}). Over $U_i$, \eqref{eq:associated-highest-weight} identifies $\cH_{\vec\lambda}$ with $\widetilde H_{\vec\lambda}\otimes_{\bbC}\O_{U_i}$. Choose a free presentation of $\Gamma(U_i,\W_{\vec\lambda}(\X_{U_i}))$ as an $\O_{U_i}$-module. Right exactness of pullback, together with the preceding theorem, globalizes this presentation on $\RC/\X_{U_i}$:
\[
\bigoplus_{j\in J}\O_{\RC}|_{\X_{U_i}}
 \longrightarrow\bigoplus_{k\in K}\O_{\RC}|_{\X_{U_i}}
 \longrightarrow\W_{\vec\lambda}|_{\X_{U_i}}
 \longrightarrow0.
\]
This is exactly the required quasi-coherence assertion~\cite[\href{https://stacks.math.columbia.edu/tag/03DL}{Definition 03DL}]{stacks-project}. Descent to $\PC_r$ follows again from \cref{cor:equivalences-Sh-QCoh}.
\end{proof}

The intended application is therefore twofold. First, $\PS_r$ gives an algebraic, base-change-compatible Kac--Moody algebra and its out-subalgebra directly from the arithmetic residue pairing. Second, $\RC$ packages the familiar coordinate representation and its associated conformal block into a sheaf that descends to pointed curves without imposing a global trivialization. This provides a natural starting point for a later treatment of relative Sato determinants, Virasoro modules and factorization within the same stack framework.  Those questions have to be addressed on suitably restricted stable moduli and by additional coherence arguments~\cite[\S4.2]{TUY}.

\end{document}